%% file: main.tex
\documentclass[10pt]{amsart}

\input{./header.tex}

\usepackage{nicefrac}

\newcommand{\conn}{\mathfrak{Cnx}}

\newcommand{\Pic}{\mathfrak{Pic}}
\newcommand{\Coul}{\mathfrak{Coul}}
\newcommand{\Str}{\mathfrak{Str}}

\newcommand{\real}{\mathfrak{r}}

\newcommand{\grad}{\operatorname{grad}}
\newcommand{\proj}{p}

\newcommand{\Ob}{\operatorname{Ob}}

\newcommand{\inv}{\operatorname{inv}}

\newcommand{\swf}{\underline{\mathrm{swf}}}
\newcommand{\SWF}{\underline{\mathrm{SWF}}}
\newcommand{\BF}{\underline{\mathrm{BF}}}

\newcommand{\attractor}{\tilde\iota}

\renewcommand{\hat}{\widehat}
\renewcommand{\tilde}{\widetilde}
\renewcommand{\bar}{\overline}

\title{Tubing the Miyazawa Invariant}
\author{Judson Kuhrman}

\begin{document}

\maketitle

\begin{abstract}
    We study the behavior of the Miyazawa invariant of 2-knots in $S^4$ with respect to tubing together of surfaces, by applying the gluing techniques of Khandhawit--Lin--Sasahira to the real Bauer--Furuta invariant. We find that the Miyazawa invariant is a 0-concordance invariant, and give a new proof that the 0-concordance monoid contains an infinite linearly independent set. 
\end{abstract}


\section{Introduction}

One point of difficulty in the study of knotted surfaces in $S^4$ is a relative dearth of useful known invariants, especially those that can distinguish smooth from topological phenomena. Whereas gauge theoretic invariants, especially those coming from Seiberg--Witten theory, have proven useful for detecting exotic smooth structures on 4-manifolds, modified versions of these invariants can contain information about knotted surfaces in $S^4$ and other small 4-manifolds. Recently, there has been interest in invariants of knotted surfaces coming from \emph{real Seiberg--Witten theory}, following the discovery of exotically (un-)knotted embeddings of $\RP^2$ in $S^4$ by Miyazawa \cite{miyazawa}.  Miyazawa's examples are distinguished by the real Bauer--Furuta degree invariant $|\deg|$. When applied to 2-knots and $\RP^2$-knots in $S^4$, we will call this invariant the \emph{Miyazawa invariant}.

One might wonder how the Miyazawa invariant interacts with natural constructions and operations associated to knotted surfaces. In \cite{kuhrman2}, the author showed that the Miyazawa invariant of a 2-knot can obstruct certain 3-manifolds from appearing as Seifert solids. In \cite{bohm-montague}, Bohm--Montague studied the behavior of the Miyazawa invariant under certain satellite operations and used this to find new examples of exotic $\RP^2$-knots in $S^4$. In this article, we will study the behavior of the Miyazawa invariant under tubing. Let $F\subseteq S^4$ be a (possibly disconnected) smoothly embedded surface and $\alpha=\{\alpha_1,\ldots,\alpha_n\}$ a collection of smoothly embedded arcs in $S^4$ whose endpoints lie on $F$ and whose interiors lie in $S^4\setminus F$. Then, we may form a new surface $F(\alpha)$ by tubing along $\alpha$. \begin{theorem}\label{thm:tubing}
    Let $L\subseteq S^4$ be a smooth link of 2-spheres. Let $\alpha=\{\alpha_1,\ldots,\alpha_{|L|-1}\}$ be a collection of arcs such that the tubed surface $L(\alpha)$ is a 2-sphere. Then, $|\deg(L(\alpha))| = |\deg(L)|$, independent of the choice of $\alpha$.
\end{theorem}
\noindent A closely related notion is that of 0-concordance of knotted surfaces. We will show that the Miyazawa invariant gives a 0-concordance invariant for 2-knots. \begin{theorem}\label{thm:0-concordance}
    If two 2-knots $R,S : S^2\hookrightarrow S^4$ are 0-concordant, then $|\deg(R)|=|\deg(S)|$.
\end{theorem}
\noindent Since $|\deg|$ is multiplicative with respect to connect-sum, \cref{thm:0-concordance} implies that it defines a homomorphism from the 0-concordance monoid to the multiplicative monoid of positive integers. We obtain new proofs that the 0-concordance monoid is not a group and that it contains an infinite linearly independent set. These facts were originally proved independently in \cite{joseph19,dai-miller} using different methods.

The Miyazawa invariant is derived from the \emph{real Bauer--Furuta invariant}. Let $X$ be a smooth, closed, oriented 4-manifold, $\sigma : X\xrightarrow{\sim} X$ an orientation-preserving involution, and $(\fs,\real)$ a real $\spinc$ structure. With some additional topological choices---in our case, a fixed basepoint $o\in X^\sigma$---the real Bauer--Furuta invariant can be defined and roughly takes the form of a $\Z_2$-equivariant stable homotopy class of maps \begin{equation*}
    \operatorname{BF}_\Re(X,\sigma,o,\fs,\real) : \bfT_\Re \longrightarrow \bfS
\end{equation*}
where $\bfT_\Re$ is the Thom spectrum associated to a certain family of Dirac operators over the real Picard torus $\Pic^0_\Re(X) = H^1(X;\R)^{-\sigma^*} / H^1(X;\Z)^{-\sigma^*}$ and $\bfS$ is the equivariant sphere spectrum. Much of this article will be spent studying gluing for $\operatorname{BF}_\Re$. Tubing surfaces in $S^4$ can be recast as a 1-surgery operation on the double branched cover. The general result which we will use to study the Miyazawa invariant is the following. \begin{theorem}\label{thm:surgery}
    Let $X$ be a smooth, closed, oriented 4-manifold, $\sigma : X\xrightarrow{\sim} X$ an orientation-preserving involution, and $o\in X^\sigma$ a fixed basepoint. Let $\gamma \subseteq X$ be an embedded closed curve satisfying the following criteria. \begin{enumerate}
        \item The involution $\sigma$ preserves $\gamma$ setwise and acts orientation-reversingly on $\gamma$.
        \item The homology class $[\gamma]$ is non-torsion.
        \item The curve $\gamma$ intersects the component $X^\sigma(o)\subseteq X^\sigma$ which contains $o$.
    \end{enumerate}
    Moreover, let $\bar\nu(\gamma)\cong B^3\times S^1$ be a closed framed tubular neighborhood such that $\sigma$ acts on $\bar\nu(\gamma)$ by \begin{equation*}
        \sigma((x_1,x_2,x_3), z) = ((x_1,x_2,-x_3), \bar z).
    \end{equation*}
    Let $X_\gamma$ be the 4-manifold obtained by 1-surgery on $\gamma$ and let $\sigma_\gamma : X_\gamma \xrightarrow{\sim} X_\gamma$ be the involution extending $\sigma|_{X \setminus \nu(\gamma)}$ over $S^2\times D^2$ in the obvious way. Let $(\fs,\real)$, resp. $(\fs_\gamma,\real_\gamma)$ be real $spin^c$ structures on $X$, resp. $X_\gamma$ which agree over $X\setminus \nu(\gamma)$. Let $o_\gamma$ be a fixed basepoint in the connected component of $X_\gamma^{\sigma_\gamma}$ corresponding to $X^\sigma(o)$. Then, \begin{equation*}
        \operatorname{BF}_\Re(X_\gamma,\sigma_\gamma, o_\gamma, \fs_\gamma,\real_\gamma) = \operatorname{BF}_\Re(X,\sigma, o, \fs,\real)|_{\Pic^0_\Re(X,\gamma)}
    \end{equation*}
    where $\Pic^0_\Re(X,\gamma) = \ker(H^1(X;\R)^{-\sigma^*} \to H^1(\gamma;\R)) / \ker(H^1(X;\Z)^{-\sigma^*} \to H^1(\gamma;\Z))$.
\end{theorem}

\noindent \cref{thm:surgery} is a real analog of \cite[Corollary~1.7]{khandhawit-lin-sasahira-ii}. We will adapt the constructions of the unfolded Seiberg--Witten--Floer spectrum and the unfolded relative Bauer--Furuta invariant \cite{khandhawit-lin-sasahira-i,khandhawit-lin-sasahira-ii}, as well as the main gluing theorem for the unfolded invariants, to the real setting. 

{

\vspace{\baselineskip}

\noindent{\bf Organization.} In \cref{section:preliminaries}, we review the construction of the real Bauer--Furuta invariant. In \cref{section:applications}, assuming \cref{thm:surgery}, we prove \cref{thm:tubing,thm:0-concordance} and study applications.  In \cref{section:3-manifold-invariants,section:relative-bf-invariants}, we define unfolded versions of the real Seiberg--Witten--Floer spectra and unfolded relative Bauer--Furuta invariants and adapt the main theorems from the non-real setting. The precise statement and proof of the main gluing theorem and the derivation of \cref{thm:surgery} can be found in \cref{subsection:gluing}. 

\vspace{0.25\baselineskip}

\noindent{\bf Warning.} Throughout the construction of the unfolded invariants and the proof of the gluing theorem, we will often label lemmas by references to analogous results in the non-real setting, especially results from \cite{khandhawit-lin-sasahira-i,khandhawit-lin-sasahira-ii}, though the literal statements are modified to fit our setting. The reader should interpret this as saying that \emph{the proof follows with no or few essential differences from the non-real case}.

\vspace{0.25\baselineskip}

\noindent{\bf Acknowlegements.} Thanks to my advisor, Ciprian Manolescu, for his continual support and guidance, and for many helpful discussions along the way. Special thanks to Remy Bohm, with whom I discussed in some detail most of the ideas of this paper. Thanks as well to Jiakai Li, Maggie Miller, and Imogen Montague for helpful conversations.

\vspace{0.25\baselineskip}

\noindent{\bf AI disclosure.} LLMs were used to proofread this article for correctness and consistency and caught several typos. AI pointed out that the duality maps in \cite{khandhawit-lin-sasahira-ii} should have a grading shift according to the kernel of the Dirac operator, which propagates to the gluing theorem for the non-torsion unfolded relative Bauer--Furuta invariants. AI also suggested the reference for the signed Miyazawa invariant mentioned in \cref{rmk:signed-invariant}. No other content and none of the text of this article was generated by AI.

}

\section{Real $\spinc$ Structures and the Real Bauer--Furuta Invariant}\label{section:preliminaries} \input{sections/preliminaries.tex}

\section{Tubing and 0-Concordance}\label{section:applications}
\input{sections/applications.tex}

\section{Unfolded Real Seiberg–Witten–Floer Spectra}\label{section:3-manifold-invariants}
\input{sections/unfolded-spectrum.tex}

\section{Unfolded Real Relative Bauer--Furuta Invariants}\label{section:relative-bf-invariants}\input{sections/unfolded-bf.tex}

\bibliographystyle{alpha}
\bibliography{biblio}

\end{document}

%% file: header.tex
\usepackage[sc]{mathpazo}

\usepackage{mathtools}
\usepackage{amssymb}
\usepackage{amsfonts}
\usepackage{mathrsfs}

\usepackage{graphicx}
\usepackage{hyperref}
\usepackage{tabularx}
\usepackage{multirow}
\usepackage{tikz-cd}
\usepackage{xcolor}
\usepackage{enumitem}
\usepackage{bm}
\usepackage[capitalise]{cleveref}
\usepackage[status=draft,layout=inline]{fixme}
\fxusetheme{color}

\DeclareFontFamily{U}{mathx}{}
\DeclareFontShape{U}{mathx}{m}{n}{<-> mathx10}{}
\DeclareSymbolFont{mathx}{U}{mathx}{m}{n}
\DeclareMathAccent{\widehat}{0}{mathx}{"70}
\DeclareMathAccent{\widecheck}{0}{mathx}{"71}

\theoremstyle{plain}
\newtheorem{proposition}{Proposition}[section]
\newtheorem{theorem}[proposition]{Theorem}
\newtheorem{lemma}[proposition]{Lemma}

\newtheorem{propdef}[proposition]{Proposition-Definition}

\theoremstyle{definition}

\newtheorem{definition}[proposition]{Definition}
\newtheorem{question}{Question}
\newtheorem{example}[proposition]{Example}

\theoremstyle{remark}
\newtheorem{remark}[proposition]{Remark}

\usepackage{etoolbox}
\patchcmd{\subsection}
  {\normalfont\bfseries}
  {\normalfont\bfseries\boldmath}
  {}{}

\newcommand{\bigmid}{\,\big|\,}
\newcommand{\Bigmid}{\,\Big|\,}

\newcommand{\Z}{\mathbb{Z}}
\newcommand{\Q}{\mathbb{Q}}
\newcommand{\R}{\mathbb{R}}
\newcommand{\C}{\mathbb{C}}

\newcommand{\RP}{\mathbb{RP}}

\newcommand{\fC}{\mathfrak{C}}

\newcommand{\fP}{\mathfrak{P}}

\newcommand{\fS}{\mathfrak{S}}

\newcommand{\fr}{\mathfrak{r}}
\newcommand{\fs}{\mathfrak{s}}
\newcommand{\ft}{\mathfrak{t}}

\newcommand{\bfD}{\mathbf{D}}

\newcommand{\bfS}{\mathbf{S}}
\newcommand{\bfT}{\mathbf{T}}

\newcommand{\bfn}{\mathbf{n}}

\newcommand{\bft}{\mathbf{t}}

\newcommand{\scrC}{\mathscr{C}}

\newcommand{\scrV}{\mathscr{V}}
\newcommand{\scrW}{\mathscr{W}}

\newcommand{\scrY}{\mathscr{Y}}

\newcommand{\cA}{\mathcal{A}}
\newcommand{\cB}{\mathcal{B}}
\newcommand{\cC}{\mathcal{C}}

\newcommand{\cG}{\mathcal{G}}
\newcommand{\cH}{\mathcal{H}}

\newcommand{\cL}{\mathcal{L}}

\newcommand{\cP}{\mathcal{P}}

\newcommand{\cV}{\mathcal{V}}
\newcommand{\cW}{\mathcal{W}}

\newcommand{\bN}{\mathbb{N}}

\newcommand{\bP}{\mathbb{P}}

\newcommand{\bZ}{\mathbb{Z}}

\DeclareMathOperator{\Aut}{Aut}

\DeclareMathOperator{\Ind}{Ind}

\newcommand{\colim}{\operatorname{colim}}
\newcommand{\im}{\operatorname{im}}
\newcommand{\coker}{\operatorname{coker}}

\newcommand{\GL}{\operatorname{GL}}

\newcommand{\Spin}{\operatorname{Spin}}
\newcommand{\Pin}{\operatorname{Pin}}

\newcommand{\spin}{\mathrm{spin}}
\newcommand{\spinc}{\spin^{c}}

\newcommand{\Dirac}{\mathord{\mathrlap{\mkern.5mu\not}D}}

%% file: sections/preliminaries.tex
\subsection{Real $\spinc$ structures} Let $M$ be a smooth, oriented 3-or-4-manifold and $\sigma : M \xrightarrow{\sim} M$ an orientation-preserving involution. A \emph{real $spin^c$ structure} on $(M,\sigma)$ is a pair $(\fs,\real)$ where $\fs$ is a $\spinc$ structure on $M$ and $\real : \fs \xrightarrow{\sim} \sigma^*\bar\fs$ is an involution lifting $\sigma$, i.e., $\real$ is a real structure on $\fs$. Equivalently, $\real$ is an order-2 lift $W \to \sigma^* W$ compatible with the Clifford multiplication, where $W$ is the spinor bundle associated to $\fs$.

The \emph{real} gauge group is the group of gauge transformations of $\fs$ which are compatible with the real structure $\real$. This is exactly the subgroup \begin{equation*}
    \cG_M^\real = \big\{ u : M \to S^1 \bigmid \sigma^* u = u^{-1} \big\} \subseteq \cG_M = \big\{ u : M \to S^1 \big\}.
\end{equation*}
Equip $M$ with a $\sigma$-invariant Riemannian metric. The group of \emph{harmonic} real gauge transformations is the subgroup \begin{equation*}
    \cG_M^{h,\real} = \big\{ u \in \cG_M^\real \bigmid u^{-1}\,du \in \cH^1(M;i\R) \big\}
\end{equation*} 
where $\cH^k$ denotes the space of harmonic $k$-forms. There is a canonical short exact sequence \begin{equation*}
    1 \longrightarrow \Z_2 \longrightarrow \cG_M^{h,\real} \longrightarrow  H^1(M;\Z)^{-\sigma^*} \longrightarrow 1
\end{equation*}
where $\Z_2=\{\pm 1\}\subseteq \cG_M^{h,\real}$ is the subgroup of constant gauge transformations and $H^1(M;\Z)$ is identified with $\pi_0(\cG_M) = [M,S^1]$. This sequence splits, but the splitting is usually not canonical. For our purposes, we will not need to nail down a splitting as a map, but we will need to identify a subgroup $H^1(M;\Z)^{-\sigma^*} \subseteq \cG^{h,\real}_{M}$. Suppose that the fixed-point set $M^\sigma$ is non-empty and choose a basepoint $o\in M^\sigma$. Let \begin{equation*}
    \cG_{M}^{h,o,\real} = \big\{ u \in \cG_M^{h,\real} \bigmid u(o) = 1 \big\}.
\end{equation*}
Then, $\cG_{M}^{h,o,\real}$ maps isomorphically to $H^1(M;\Z)^{-\sigma^*}$ and we have $\cG_M^{h,\real} \cong \cG_{M}^{h,o,\real} \times H^1(M;\Z)^{-\sigma^*}$.

\subsection{Real $\spin$ structures} Suppose that $\ft$ is a $\spin$ structure on $M$ such that $\sigma^*\ft=\ft$ and let $\fs = \ft^c$ be the associated $\spinc$ structure. Suppose that either $M^\sigma\neq\emptyset$ and $\operatorname{codim} M^\sigma = 2$, or that $M^\sigma=\emptyset$ and $\ft$ is not the pullback of any $\spin$ structure on $M/\sigma$. Then, $\sigma$ lifts to an order-4 automorphism $\tilde\sigma :\ft \xrightarrow{\sim} \ft$ such that $\tilde\sigma^2 = -1$ \cite[Proposition~2.1]{montague}. There are exactly two such lifts, which differ by the $\spin$ flip $-1$. The quaternion $j$ acts on the spinor bundle $W$ associated to $\ft$ by right multiplication, inducing an isomorphism $\jmath : \fs \xrightarrow{\sim} \bar\fs$ with $\jmath^2=-1$. The composition $\real = \tilde\sigma \circ \jmath$ is a real structure on $\fs$. We call $(\ft,\tilde\sigma)$ a \emph{real $spin$ structure} and $(\fs,\real)$ the \emph{induced real $spin^c$ structure}. Note that the real structure $\real$ depends on the choice of lift $\tilde\sigma$, but the two real structures are conjugate by the constant gauge transformation $i$.

\subsection{The real Bauer--Furuta invariant} Let $X$ be a smooth, closed, oriented 4-manifold, $\sigma: X\xrightarrow{\sim} X$ an orientation-preserving involution, and $(\fs,\real)$ a real $\spinc$ structure on $(X,\sigma)$. Endow $X$ with a $\sigma$-invariant Riemannian metric and $W$ with the induced Hermitian metric. Let $\conn$ be the space of unitary $\spinc$ connections on the spinor bundle $W$. The real structure $\real$ acts on $\conn$ by $\real(A) = \real \circ A \circ \real$. By an averaging argument, the space $\conn^\real$ of \emph{real} (i.e., $\real$-fixed) connections is non-empty. Fixing a base real connection $A_0\in \conn^{\real}$, we may identify $\conn^\real \cong \Omega^1(X;i\R)^{-\sigma^*}$. 

The \emph{space of Seiberg--Witten pairs} is $\cC = \conn \times \Gamma(W^+) \cong \Omega^1(X;i\R)\times \Gamma(W^+)$. The real structure induces an involution on the space of pairs, with fixed points $\cC^\real = \conn^\real \times \Gamma(W^+)^\real \cong \Omega^1(X;i\R)^{-\sigma^*} \times \Gamma(W^+)^\real$. We may take the base connection $A_0$ to be harmonic, i.e., to have harmonic curvature $F_{A_0}$, and consider the \emph{real Coulomb slice}\begin{equation*}
    \Coul_X^\real = (\ker d^*)^{-\sigma^*} \oplus \Gamma(W^+)^{\real} \subseteq \cC.
\end{equation*}
The first iteration of the \emph{real Seiberg--Witten map} is the map \begin{equation*}
    \begin{gathered}
        \tilde{sw}_\Re : \Coul_X^\real \times \cH^1(X)^{-\sigma^*} \longrightarrow \big(\Omega^2_+(X;i\R)^{-\sigma^*} \oplus \Gamma(W^-)^{\real}\big)\times \cH^1(X)^{-\sigma^*}.
    \end{gathered}
\end{equation*}
defined as $\tilde{sw}_\Re = \tilde l + \tilde c$ where \begin{equation*}
    \begin{gathered}
        \tilde l (a, \phi, h) = \Big( d^+ a, D_{A_0 + ih}\phi, h \Big) \\
        \tilde c(a, \phi, h) = \Big( \frac 12 F^+_{A_0^t} - (\phi\phi^*)_0, a\cdot \phi, h \Big).
    \end{gathered}
\end{equation*}
Suppose now that $X^\sigma$ is non-empty and choose a basepoint $o\in X^\sigma$. The group $\cG_X^{h,o,\real}$ acts freely on the domain and target of $sw_\Re$. The maps $l,c$ are equivariant with respect to this action and so descend to maps $l,c$ on the quotient. After taking appropriate Sobolev completions, we have a map \begin{equation*}
    sw_\Re = l + c : L^2_k\Big( \Coul_X^\real \times \cH^1(X)^{-\sigma^*} \Big) / \cG_{X}^{h,o,\real} \to L^2_{k-1}\Big( \big(\Omega^2_+(X;i\R)^{-\sigma^*} \oplus \Gamma(W^-)^{\real}\big)\times \cH^1(X)^{-\sigma^*} \Big) / \cG_X^{h,o,\real}
\end{equation*}
of bundle maps over the \emph{real Picard torus} \begin{equation*}
    \Pic^0_\Re(X) = \frac{H^1(X;\R)^{-\sigma^*}}{H^1(X;\Z)^{-\sigma^*}} \cong \cH^1(X)^{-\sigma^*} / \cG_X^{h,o,\real}.
\end{equation*}
Applying finite-dimensional approximation to this map in the sense of \cite{bauer-furuta} gives the real Bauer--Furuta invariant; see also \cite{baraglia}. This takes the form of a $\Z_2$-equivariant stable homotopy class of maps \begin{equation*}
    BF_\Re(X,\sigma,o,\fs,\real) : \bfT_\Re \to \bfS
\end{equation*}
where $\bfT_\Re$ is a rank-$b_2^+(X)^{-\sigma^*}$ desuspension of the Thom spectrum of the virtual index bundle over $\Pic^0_\Re(X)$ associated to the real Dirac operator, and $\bfS$ is the $\Z_2$-equivariant sphere spectrum. The $\Z_2$ action on both sides comes from the action of the constant real gauge transformations. A standard homotopy argument shows that the invariant depends on the basepoint $o$ only in as much as it depends on the component of $X^\sigma$ in which $o$ lies.

With the construction we have given, the real Bauer--Furuta invariant is only-well defined up to automorphisms of $\bfS$. The automorphism group is $\Aut(\bfS)\cong\Z_2\times\Z_2$, the group of units in the Burnside ring $\cA(\Z_2)$. If $(\fs,\real)$ is induced by a real $\spin$ structure $(\ft\,,\tilde\sigma)$, then the quaternion $j$ induces a complex structure on the real Dirac index bundle. In this case, given a real homology orientation, the real Bauer--Furuta invariant can be refined to a $\Z_4$-equivariant stable homotopy class, well-defined up to the $\Z_4$-action. In particular, the orientation of $\bfS$ is canonically determined by the homology orientation and the complex structure. Note that the complex structure on the real Dirac index depends on the choice of real $\spin$ structure, including the choice of $\spin$ lift.

\subsection{The Miyazawa invariant} Suppose that $S:S^2\hookrightarrow S^4$ is a smoothly embedded 2-knot. Let $\Sigma_2(S)$ be the double branched cover of $S^4$ along $S$ and let $\sigma : \Sigma_2(S) \xrightarrow{\sim} \Sigma_2(S)$ be the covering involution. The 2-knot $S$ is determined up to isotopy by the pair $(\Sigma_2(S),\sigma)$. Every $\spinc$ structure on $\Sigma_2(S)$ carries at most one real structure up to isomorphism. For all real $\spinc$ structures $(\fs,\real)$ on $(\Sigma_2(S),\sigma)$, the formal dimension of the real Seiberg--Witten moduli space is zero, and the real Bauer--Furuta invariant takes the form of a $\Z_2$-equivariant stable homotopy class of maps \begin{equation*}
    \operatorname{BF}_\Re(\Sigma_2(S),\sigma,\fs,\real) : \bfS \longrightarrow \bfS,
\end{equation*}
well-defined up to automorphisms of $\bfS$. We omit the basepoint $o$ since the fixed-point set $\Sigma_2(S)^\sigma \cong S$ is connected. \begin{definition}[Miyazawa Invariant]
    The \emph{Miyazawa invariant} of $(S,\fs)$ is the absolute value of the mapping degree of the real Bauer--Furuta invariant,  \begin{equation*}
        |\deg(S,\fs)| = \big|\deg(\operatorname{BF}_\Re(\Sigma_2(S),\sigma,\fs,\real))\big| \in \bZ_{\geq 0}.
    \end{equation*}
    For the unique self-conjugate $\spinc$ structure $\fs_0$, we write $|\deg(S)| = |\deg(S,\fs_0)|$.
\end{definition}\begin{remark}\label{rmk:signed-invariant}
    The self-conjugate $\spinc$ structure $\fs_0$ is induced by a unique $\spin$ structure. A choice of real homology orientation along with a choice of $\spin$ lift of $\sigma$ gives a canonical orientation of the real Dirac index bundle, and so $|\deg(S)|$ can be refined to a signed invariant $\deg(S)$. Moreover, the sign does not depend on the choice of $\spin$ lift. However, the sign does not afford us any new information. Indeed, according to \cite[Remark~3.10]{kang-park-taniguchi}, the signed invariant is uniquely determined by $\deg(S) \equiv 1\pmod 4$. Equivalently, $\deg(S)$ is determined by the orientation of the framed real Seiberg--Witten moduli space such that the unique real reducible is counted with a positive sign.
\end{remark}

\noindent The following lemma records some basic properties of $|\deg|$. \begin{lemma} \cite{miyazawa}
    \begin{enumerate}
        \item Let $U\subseteq S^4$ be an unknotted 2-sphere. Then, $|\deg(U)|=1$.
        \item Let $S_1,\ldots,S_g\subseteq S^4$ be 2-knots and let $\fs_i:i\in\{1,\ldots,g\}$ be real $\spinc$ structures on $\Sigma_2(S_i)$. Then, \begin{equation*}
            |\deg(S_1\#\cdots\# S_g ,\fs_1\#\cdots\# \fs_g)| = \prod_{i=1}^{g} |\deg(S_i,\fs_i) |.
        \end{equation*}
    \end{enumerate}
\end{lemma}

%% file: sections/applications.tex
\subsection{Tubing}\label{section:tubing} Let $U\sqcup U\subseteq S^3$ be a 2-component unlink. Let $D\sqcup D\subseteq B^4$ be a properly embedded disjoint boundary-parallel pair of disks bounded by $U\sqcup U$ and let $A\subseteq B^4$ be a properly embedded boundary-parallel annulus bounded by $U\sqcup U$ such that $(D\sqcup D)\cup A$ is a piecewise-smoothly embedded sphere bounding a 3-ball in $B^4$. Let $X$ be a smooth 4-manifold and $F\subseteq X$ a smoothly embedded surface. Let $\alpha$ be a smoothly embedded arc in $X$ with endpoints on $F$ and with interior in $X\setminus F$ and consider a small ball $B^4\subseteq X$ such that $\alpha$ is contained in the interior and $F\cap B^4 \cong D\sqcup D$. \begin{definition}[Tubing]
    \emph{Tubing $F$ along $\alpha$} produces the surface \begin{equation*}
        F(\alpha) = (F\setminus (D\sqcup D)) \cup A.
    \end{equation*}
    Likewise, we can tube along a collection of disjoint arcs $\alpha=\{\alpha_1,\ldots,\alpha_n\}$ using disjoint tubular neighborhoods. Up to isotopy (and smoothing corners), the surface $F(\alpha)$ depends only on the relative homotopy class of $\alpha$. Note that we need to make additional choices if we want to specify a parameterization of $F(\alpha)$; cf. \cite[Remarks~5.3]{gabai20lightbulb}.
\end{definition}

Now, consider a surface $F\subseteq S^4$. Let $\Sigma_2(F)$ be the double branched cover of $F$ and $\sigma_F : \Sigma_2(F) \xrightarrow{\sim} \Sigma_2(F)$ the branching involution. An arc $\alpha$ as above lifts to a closed curve $\tilde\alpha$ which intersects the fixed set $\Sigma_2(F)^{\sigma_F}\cong F$ in two points, the lifts of the endpoints. On the double branched cover, tubing has the effect of removing \begin{equation*}
    \bar\nu(\alpha) = \Sigma_2(B^4, D\sqcup D) \cong B^3\times S^1
\end{equation*}
and replacing it with \begin{equation*}
    \Sigma_2(B^4, A) \cong S^2\times D^2.
\end{equation*}
That is, $\Sigma_2(F(\alpha))$ is obtained from $\Sigma_2(F)$ by an equivariant 1-surgery along $\tilde\alpha$. We can apply the surgery theorem \cref{thm:surgery} to prove \cref{thm:tubing}. \begin{proof}[Proof of \cref{thm:tubing}]
    If $L$ consists of a single component, there is nothing to prove. Otherwise, we may reduce to the case that $L=L_1\cup L_2$ consists of exactly two components and $\alpha$ is a single arc. Indeed, by sliding tubes over each other, we can assume all arcs $\alpha_i$ have an endpoint in a common component of $L$. Then, any collection of arcs may be replaced by any other up to relative homotopy by replacing arcs one at a time.

    By definition, $|\deg(L(\alpha))| = |\deg(\operatorname{BF}_\Re(\Sigma_2(L(\alpha)), \sigma_\alpha, \fs_\alpha,\real_\alpha))|$ where $\fs_\alpha$ is the unique self-conjugate $\spinc$ structure on $\Sigma_2(L(\alpha))$ and $\real_\alpha$ its unique real structure. There is likewise a self-conjugate $\spinc$ structure $\fs$ on $\Sigma_2(L)$ and it carries a unique real structure $\real$. For any choice of basepoint $o$, one can check that the curve $\gamma=\tilde\alpha$ satisfies the hypotheses of \cref{thm:surgery} so that \begin{equation*}
        \operatorname{BF}_\Re(\Sigma_2(L(\alpha)), \sigma_{L(\alpha)}, \fs_\alpha,\real_\alpha) = \operatorname{BF}_\Re(\Sigma_2(L),\sigma_L, o, \fs, \real)|_{\Pic^0_\Re(\Sigma_2(L), \,\tilde\alpha)}
    \end{equation*}
    Since $H^1(\Sigma_2(L);\R)^{-\sigma_L^*} = H^1(\Sigma_2(L);\R)$ has rank 1 generated by $[\tilde\alpha]$, it follows that the relative Picard torus $\Pic^0_\Re(\Sigma_2(L), \tilde\alpha)$ consists of a single point. Thus, \begin{equation*}
        \operatorname{BF}_\Re(\Sigma_2(L(\alpha)), \cdots) = \operatorname{BF}_\Re(\Sigma_2(L),\cdots)|_{*}.
    \end{equation*} 
    The righthand side above does not depend on $\alpha$.
\end{proof}

\begin{example}[Split links]\label{ex:split-links}
    Suppose $L=L_1\sqcup\ldots\sqcup L_g$ is a smoothly split link, i.e., the components $L_i$ are contained in disjoint smooth 4-balls. Then, we can choose a collection of arcs $\alpha$ so that $L(\alpha) = L_1\#\ldots\#L_g$. By \cite[Proposition~3.6]{miyazawa}, \begin{equation*}
        |\deg(L)| = |\deg(L_1\#\cdots\#L_g)| = \prod_{i=1}^g|\deg(L_i)|.
    \end{equation*}
\end{example} \begin{example}[Parallel copies]
    Suppose that $L=R^-\cup R^+$ consists of two parallel copies of a 2-knot $R$. There is a tubular neighborhood $\nu(R)\cong S^2\times D^2$ containing $L$ such that $L$ is identified with $S^2\times\{p^-,p^+\}$. Then, we can tube the two components of $L$ together to produce a 2-sphere which bounds a ball inside this tubular neighborhood. Therefore, \begin{equation*}
        |\deg(L)| = |\deg(U)|=1.
    \end{equation*}
\end{example}

\subsection{Ribbon concordance and 0-concordance} Concordance of knots in $S^3$ is a rich subject. By contrast, an old theorem of Kervaire \cite{kervaire} says that all 2-knots in $S^4$ are concordant (a generalization for higher-genus surfaces in arbitrary 4-manifolds was proved by Sunukjian \cite[Theorem~6.1]{sunukjian15}). Therefore, in order to say anything interesting about concordance of 2-knots, one must restrict to concordances with some-or-other additional properties.

A \emph{concordance} of 2-knots $R,S:S^2\hookrightarrow S^4$ is a smooth, proper embedding $C : S^2\times [0,1] \hookrightarrow S^4\times [0,1]$ such that $C|_{S^2\times\{0\}}=R\times \{0\}$ and $C|_{S^2\times\{1\}}=S \times \{1\}$. The concordance $C$ is called a \emph{ribbon concordance} if the $[0,1]$ coordinate on $S^4\times [0,1]$ pulls back along $C$ to a Morse function with critical points of  index 0 and 1 only, in which case we say $R$ is \emph{ribbon-concordant to} $S$ and write $R\leq S$\footnote{A theorem of Agol \cite{agol} says that ribbon concordance of knots in $S^3$ is a partial order. The analogous question for 2-knots remains open.}. More generally, the concordance $C$ is a \emph{0-concordance} if the $[0,1]$ coordinate pulls back to a Morse function with distinct critical values such that every regular level set is a disjoint union of 2-spheres, in which case we say that $R,S$ are \emph{0-concordant}. By \cite[Lemma~8.1]{sunukjian15} every 0-concordance can be split into a pair of ribbon concordances $R\leq T\geq S$. Conversely, every ribbon concordance is manifestly a 0-concordance. In this way, 0-concordance is the equivalence relation generated by ribbon concordance. With definitions in place, let us prove \cref{thm:0-concordance}.
\begin{proof}[Proof of \cref{thm:0-concordance}]
    By the discussion above, it suffices to consider the case of ribbon concordance, for which we may apply \cref{thm:tubing}. Indeed, $R$ is ribbon concordant to $S$ if and only if $S$ can be built up to isotopy by tubing together the components of a split link \begin{equation*}
        L = R \sqcup U_1 \sqcup \cdots \sqcup U_{g-1}
    \end{equation*}
    where the $U_i$ are all unknotted. By \cref{ex:split-links}, we have \begin{equation*}
        |\deg(S)| = |\deg(L)| = |\deg(R)|\times \prod_{i=1}^{g-1} |\deg(U_i)| = |\deg(R)|.
    \end{equation*}
\end{proof}

\cref{thm:tubing,thm:0-concordance} have been stated only for the real $\spin$ structure. However, we can consider other real $\spinc$ structures so long as we can properly identify real $\spinc$ structures before and after tubing. Rather imprecisely, if two real $\spinc$ structures before and after tubing satisfy the hypotheses of \cref{thm:surgery}, we will say that they \emph{match}. In the case that $S$ is a \emph{ribbon 2-knot}, i.e., the unknot $U$ is ribbon-concordant to $S$, every $\spinc$ structure on $\Sigma_2(S)$ matches the unique torsion $\spinc$ structure on $\Sigma_2(U\sqcup \ldots \sqcup U) \cong (S^3\times S^1)^{\# g}$. Therefore, we have the following. \begin{proposition}\label{prop:ribbon}
    Let $S$ be a ribbon 2-knot. Then, for all real $spin^c$ structures $(\fs,\real)$ on the double branched cover, \begin{equation*}
        |\deg(S,\fs,\real)|=1.
    \end{equation*} \qed
\end{proposition} 

The set of 0-concordance classes of 2-knots forms a commutative monoid under the connect-sum operation; let us call this monoid $\scrC_0$. Since the real $\spin$ Miyazawa invariant is multiplicative with respect to connect-sum, it defines a homomorphism to the multiplicative monoid of odd positive integers, which is isomorphic to the additive monoid $\bN_0^\infty$. This homomorphism turns out to be surjective. Therefore, the 0-concordance monoid $\scrC_0$ contains a submonoid isomorphic to $\bN_0^\infty$. This fact has been proven independently by a few authors \cite{dai-miller,joseph19}. In the references just cited, the basis for $\bN_0^\infty$ consists of 2-twist spins of appropriately chosen knots in $S^3$. Let us give a different example of a family of 2-knots representing a basis. 

Let $K\subseteq S^3$ be a knot and let $\tau^m\rho^n(K)\subseteq S^4$ be the $m$-twist $n$-roll spin of $K$ as defined in \cite{litherland}. In \cite{miyazawa}, it is shown that $|\deg(\tau^m\rho^n(K))| = 1$ except possibly when $m+2n\equiv 2\pmod 4$. In the case $m+2n \equiv 2\pmod 4$, the Miyazawa invariant is given by \begin{equation*}
    |\deg(\tau^m\rho^n(K))| = |\deg(K)| = |\chi(\tilde{HMR}(\Sigma_2(K), \fs_0))|,
\end{equation*} the Euler characteristic of the tilde version of real monopole Floer homology at the self-conjugate $\spinc$ structure \cite{li-manolescu}. For different knots $K$, this takes all odd positive values. \begin{proposition}
    The Miyazawa invariant begets a surjective homomorphism $\scrC_0 \to \bN_0^\infty$. \qed
\end{proposition}
\begin{proposition}
    Let $K_1,K_2,K_3,\ldots$ be any collection of knots in $S^3$ such that the values $|\deg(K_i)|$ are distinct prime numbers. Then, the classes represented by the roll-spins $\rho(K_i)$ are linearly independent in $\scrC_0$.
\end{proposition} \begin{proof}
    This follows from the fact that $|\deg(\rho(K))|=|\deg(K)|$. 
\end{proof} \begin{remark}
    The most well-studied source for obstructions to 0-concordance and ribbon concordance is the Alexander module. For any knot $K$, the spun knot $\Spin(K)$ and roll-spun knot $\rho(K)$ have isomorphic Alexander modules. Since the Miyazawa invariants of $\Spin(K)$ and $\rho(K)$ can be different, the Miyazawa invariant gives a different obstruction to a 2-knot being 0-concordant to the unknot.

    Li has recently shown \cite{li26} that the \emph{total} Euler characteristic (over all real $\spinc$ structures) is related to the Alexander polynomial of $K$ by \begin{equation*}
        \chi(\tilde{HMR}(\Sigma_2(K))) = \Delta_K(i),
    \end{equation*}
    mirroring the corresponding result of Srivastava in real Heegaard Floer theory \cite{srivastava}. It remains to be seen whether there is any similarly classical interpretation of the Euler characteristic at a fixed real $\spinc$ structure. The author wonders whether there is some intrinsically 4-dimensional interpretation for any of this that extends to an interpretation of the Miyazawa invariant for all 2-knots. \begin{question}
        Is the Miyazawa invariant of 2-knots related to some classical invariants, e.g., those derived from the Alexander module?
    \end{question}
    \noindent At any rate, the Miyazawa invariant cannot be derived solely from the Alexander module, as we have just discussed. As such, we leave this question open to interpretation.
\end{remark}

%% file: sections/unfolded-spectrum.tex
In this section, we adapt the construction of the unfolded Seiberg--Witten--Floer spectrum \cite{khandhawit-lin-sasahira-i} to the real setting. We begin by setting up the approriate projectivized stable homotopy categories. These are a modification of the typical $S^1$- and $\Pin(2)$-equivariant stable homotopy categories used in Seiberg--Witten Floer homotopy theory, made to account for the observation that $\Z_2$-equivariant real monopole invariants are often defined only ``up to sign''. We then move on to the construction and properties of the unfolded Floer spectra, using an adaptation of the approach in \cite{khandhawit-lin-sasahira-i}.

\subsection{Stable homotopy categories and projectivization}\label{section:categories} We let $\fC_\Re, \fS_\Re,\fS_\Re^*$ denote the real $\Z_2$-equivariant versions of the $S^1$-equivariant Spanier--Whitehead categories $\fC,\fS,\fS^*$ used in \cite{khandhawit-lin-sasahira-i,khandhawit-lin-sasahira-ii}. The objects of the category $\fC_\Re$ are triples $(A,m,n)$ where $A$ is a pointed $\Z_2$-space equivalent to a finite $\Z_2$-CW complex, $m$ is an even integer, and $n$ is a rational number. The morphisms are  \begin{equation*}
    \mathfrak{C}_\Re((A,m,n),(A',m',n')) = \colim_{k,l\to\infty}\big[ (\R^k\oplus\widetilde{\R}^l)^+\wedge A, (\R^{k+m-m'}\oplus\widetilde{\R}^{l+n-n'})^+\wedge A' \big]_{\Z_2}.
\end{equation*}
Here $\R$, resp. $\widetilde{\R}$ are the trivial, resp. non-trivial one-dimensional real representations of $\Z_2$. When $n-n'$ is not an integer, the morphisms are implicitly taken to be empty. The objects of $\fS_\Re$ are direct systems $Z = Z_1\rightarrow Z_2 \rightarrow Z_3 \rightarrow \cdots$ in $\fC_\Re$ and the morphisms are given by $\fS_\Re(Z,Z') = \lim_{\infty \leftarrow m}\lim_{n\rightarrow \infty} \fC_\Re(Z_m,Z'_n)$. Likewise, the objects of $\fS^*_\Re$ are inverse systems $\bar Z = \bar Z_1 \leftarrow Z_2 \leftarrow Z_3 \leftarrow \cdots $ and the morphisms are $\fS^*_\Re(\bar Z, \bar Z') = \lim_{\infty \leftarrow n}\lim_{m\rightarrow \infty}\fC_\Re(\bar Z_m, \bar Z'_n)$. The suspension/desuspension functors extend canonically to functors on $\fS_\Re,\fS^*_\Re$.

For a finite-dimensional real $\Z_2$-representation $E$, there are suspension, desuspension functors $\Sigma^E, \Sigma^{-E}$ given on objects of $\fC_\Re$ by \begin{equation*}
    \Sigma^E(A,m,n) = (E^+\wedge A, m,n), \qquad
    \Sigma^{-E}(A,m,n) = (E^+ \wedge A, m + 2\dim_\R E(\R), n + 2\dim_{\R} E(\widetilde{\R}))
\end{equation*}
where $E(\R)$, $E(\widetilde{\R})$ are the isotypic components of $E$. There are also formal suspension/desuspension functors for $m'\in 2\Z,n'\in\Q$ given on objects of $\fC_\Re$ by \begin{equation*}
    ((A,m,n),m',n') = (A,m+m',n+n').
\end{equation*}
The suspension/desuspension functors extend canonically to functors on $\fS_\Re$ and $\fS^*_\Re$.
\begin{remark}\label{rmk:non-natural}
    Since $\GL(n,\R)$ is disconnected, there is no canonical homotopy class of trivializations of the isotypic components of $E$. This means that while $(A,m,n)$ is isomorphic to $(E^+\wedge A, m+\dim_\R E(\R), n+\dim_\R E(\widetilde{\R}))$, this isomorphism is not canonical (cf. the discussion following \cite[Definition~3.11]{konno-miyazawa-taniguchi24}). However, there is a canonical natural isomorphism \begin{equation*}
        (A,m,n) \equiv ((E\oplus E)^+\wedge A,m+2\dim_\R E(\R),n+2\dim_\R E(\widetilde{\R})).
    \end{equation*} The peculiar definition of the desuspension functor is to account for this observation, so that $\Sigma^{-E}\Sigma^E$ is canonically naturally isomorphic to the identity functor.
\end{remark} 

As discussed in \cref{rmk:non-natural}, the fact that $\GL(n,\R)$ has two components causes some annoyance for us. We have already encountered this when discussing the real Bauer--Furuta invariant of closed 4-manifolds. This annoyance gets multiplied when we want to define smash products in the stable category $\fC_\Re$. It will turn out to be more convenient in a number of ways if we work in a sort of projectivized category, which we now proceed to describe. This is the category in which our Floer spectra will most naturally live. Let $\bfS=(S^0,0,0)$ and let $Z=(A,m,n), Z'=(A',m',n')\in\Ob(\fC_\Re)$. Then, the commutative group $\Aut(\bfS)$ acts on $\fC_\Re(Z,Z')$. If $f : Z\to Z'$ is represented by maps \begin{equation*}
    f_{k,l} : \big(\R^{k}\oplus\tilde{\R}^{l}\big)^+ \wedge A \to \big(\R^{k'}\oplus\tilde{\R}^{l'}\big)^+ \wedge A',\quad k'=k+m-m',\,l'=l+n-n'
\end{equation*}
and similarly for $u\in\Aut(\bfS)$, then $f\cdot u$ is the morphism represented by $f_{k,l}\circ (u_{k,l}\wedge Id_A)$, or equivalently $(u_{k',l'}\wedge Id_{A'})\circ f_{k,l}$. This action is natural and extends naturally to actions on morphisms in $\fS_\Re,\fS^*_\Re$. \begin{definition}[Projectivization]
    The \emph{projectivization} $\bP(\fC_\Re)$ is the category whose objects are objects of $\fC_\Re$ and whose morphisms are equivalence classes $[f] \in  \fC_\Re(Z,Z') / \Aut(\bfS)$. The projectivizations $\bP(\fS_\Re),\bP(\fS^*_\Re)$ are defined similarly.
\end{definition} \begin{remark}
    The endomorphisms of $\bfS$ in $\fC_\Re$ can be identified with the Burnside ring $\cA(\Z_2) \cong \Z[x] / (x^2 - 2x)$. Then, the automorphisms are identified with the group of units, \begin{equation*}
        \Aut(\bfS) \cong \cA(\Z_2)^\times \cong \Z_2 \times \Z_2, 
    \end{equation*}
    generated by $-1$ and $x-1$.
\end{remark}

The projectivized category $\bP(\fC_\Re)$ can be made into a symmetric monoidal category with a smash product, which we define now. \begin{propdef}[Smash product]
    The smash product of objects in $\bP(\fC_\Re)$ is \begin{equation*}
        (A_1,m_1,n_1) \wedge (A_2,m_2,n_2) = (A_1\wedge A_2, m_1+m_2,n_1+n_2).
    \end{equation*}
    The smash product of morphisms in $\bP(\fC_\Re)$ is defined as follows. Let $[f_i] \in \bP(\fC_\Re)((A_i,m_i,n_i), (A_i',m_i',n_i')):i\in\{1,2\}$ be represented by maps \begin{equation*}
        f_{i,k,l} : \big(\R^{k}\oplus\tilde{\R}^{l}\big)^+ \wedge A_i \to \big(\R^{k+m_i-m_i'}\oplus\tilde{\R}^{l+n_i-n_i'}\big)^+ \wedge A_i'.
    \end{equation*}
    Then, $[f_1]\wedge [f_2]$ is represented by \begin{equation*} \begin{gathered}
            ([f_1]\wedge [f_2])_{k_1+k_2,l_1+l_2} : \big( \R^{k_1} \oplus \R^{k_2} \oplus \tilde{\R}^{l_1} \oplus \tilde{\R}^{l_2}\big)^+\wedge A_1\wedge A_2 \\ 
            \longrightarrow  \big( \R^{k_1+m_1-m_1'} \oplus \R^{k_2+m_2-m_2'} \oplus \tilde{\R}^{l_1+n_1-n_1'} \oplus \tilde{\R}^{l_2+n_2-n_2'}\big)^+\wedge A_1'\wedge A_2'
        \end{gathered}
    \end{equation*}
    The smash product is a well-defined operation, and $\bP(\fC_\Re)$ has the structure of a symmetric monoidal category with product $\wedge$ and unit $\bfS$.
\end{propdef} \begin{proof}
    The proof is the same as in the $S^1$-equivariant case \cite[\textsection~4.2]{khandhawit-lin-sasahira-ii}, with the caveat that commuting real representations past each other may pick up nontrivial automorphisms of $\bfS$. In order for the smash product of morphisms to be well-defined on $\fC_\Re$, we would need \begin{equation*}
        \Sigma^{E} (f_1\wedge f_2) \simeq (\Sigma^{E} f_1) \wedge f_2 \simeq f_1 \wedge (\Sigma^{E} f_2)
    \end{equation*}
    for all representative maps $f_1,f_2$ and $E=\R^k\oplus\tilde{\R}^l$. At the level of maps, these morphisms can potentially differ by commuting stabilizations past each other. However, after we quotient by $\Aut(\bfS)$, this discrepancy is eliminated and there are no other essential differences from the $S^1$-equivariant case.
\end{proof} \begin{remark}
    While our definition of the smash product works in $\bP(\fC_\Re)$, we have not really given the correct definition of the smash product \emph{in $\fC_\Re$ itself}. The issues with the smash product in $\fC_\Re$ can be fixed (cf. \cite{may-alaska}). That said, this does not seem to fix the well-definedness issues we will encounter for the Floer spectra, so we will not bother.
\end{remark}

Since the action of $\Aut(\bfS)$ extends to $\fS_\Re,\fS_\Re^*$, we can projectivize these categories in the same way. Alternatively, rather than projectivize $\fS_\Re,\fS^*_\Re$, we could first projectivize and then form the analogous categories $\fP_\Re$, resp. $\fP^*_\Re$ of direct, resp. inverse systems in $\bP(\fC_\Re)$. Sometimes it is more convenient to work in $\fP_\Re,\fP^*_\Re$, especially because the smash product gives the latter categories the structure of $\bP(\fC_\Re)$-modules. The following lemma ensures that this perspective is equivalent. \begin{lemma}\label{lem:projectivize-first}
    There are canonical equivalences of categories $\bP(\fS_\Re)\xrightarrow{\sim} \fP_\Re$ and $\bP(\fS^*_\Re)\xrightarrow{\sim} \fP^*_\Re$.
\end{lemma}\begin{proof}
    We focus on the case for $\fS_\Re$. The case for $\fS^*_\Re$ is completely analogous. We define a functor $[-] : \bP(\fS_\Re) \to \fP_\Re$ as follows. Given an object \begin{equation*}
        \begin{tikzcd}
            Z = \big(Z_1 \ar[r,"z_1"] & Z_2 \ar[r,"z_2"] & Z_3 \ar[r,"z_3"] & \cdots\big) \in \Ob(\bP(\fS_\Re)),
        \end{tikzcd}
    \end{equation*}
    we define \begin{equation*}
        \begin{tikzcd}
            {[Z]} = \big(Z_1 \ar[r,"{[z_1]}"] & Z_2 \ar[r,"{[z_2]}"] & Z_3 \ar[r,"{[z_3]}"] & \cdots\big) \in \Ob(\fP_\Re),
        \end{tikzcd}
    \end{equation*}
    where $[z_i]$ is the equivalence class of $z_i$ in $\bP(\fC_\Re)(Z_i,Z_{i+1})=\fC_\Re(Z_i,Z_{i+1}) / \Aut(\bfS)$. Quotients by finite group actions commute with colimits and cofiltered limits, so there are canonical isomorphisms \begin{equation}\label{eq:quotient-commutes}
        \begin{gathered}
            \bP(\fS_\Re)(Z,Z') = \Big( \lim_{\infty \leftarrow m}\lim_{n\rightarrow \infty} \fC_\Re(Z_m,Z'_n) \Big) / \Aut(\bfS) \\
            \cong \lim_{\infty \leftarrow m}\lim_{n\rightarrow \infty} \Big( \fC_\Re(Z_m,Z'_n) / \Aut(\bfS) \Big) = \fP_\Re([Z], [Z'])
        \end{gathered}
    \end{equation}
    for all objects $Z,Z'$ of $\fS_\Re$. We define $[-]$ on morphisms by sending $f\in \bP(\fS_\Re)(Z,Z')$ to the corresponding element of $\fP_\Re([Z],[Z'])$ under \eqref{eq:quotient-commutes}. The functor $[-]$ is fully faithful and essentially surjective, giving an equivalence of categories.
\end{proof}

We can formulate duality between objects of $\fP_\Re,\fP^*_\Re$ (or equivalently between objects of $\bP(\fS_\Re),\bP(\fS^*_\Re)$, by \cref{lem:projectivize-first}) analogously to \cite[\textsection~4.3]{khandhawit-lin-sasahira-ii}. Let us recall the definitions. \begin{definition}[Duality of ind- and pro-spectra]
    A \emph{duality} between objects $Z\in\Ob(\fP_\Re),\bar Z\in\Ob(\fP^*_\Re)$ consists of elements \begin{equation*}\begin{gathered}
                \epsilon \in \lim_{\infty \leftarrow m}\lim_{n\rightarrow \infty} \bP(\fC_\Re)(\bar Z_n \wedge Z_m, \bfS) \\
                \eta \in \lim_{\infty \leftarrow n}\lim_{m\rightarrow \infty} \bP(\fC_\Re)(\bfS,Z_m\wedge \bar Z_n)
        \end{gathered}
    \end{equation*}
    represented by families $\{\epsilon_{mn}:\bar Z_n \wedge Z_m \to \bfS\}_{m>0,n\gg m}, \{\eta_{mn}:\bfS\to Z_m\wedge\bar Z_n\}_{n>0,m\gg n}$ such that the compositions \begin{equation*}\begin{tikzcd}
            Z_m \cong \bfS\wedge Z_m \ar[r,"\eta_{m'n}\wedge Id"] & Z_{m'}\wedge \bar Z_n\wedge Z_m \ar[r,"Id\wedge\epsilon_{mn}"] & Z_{m'} \wedge \bfS \cong Z_{m'},\\
            \bar Z_{n'} \cong \bar Z_{n'}\wedge \bfS \ar[r, "Id\wedge \eta_{mn}"] & \bar Z_{n'}\wedge Z_m\wedge\bar Z_{n}\ar[r, "\epsilon_{mn'}\wedge Id"] & \bfS\wedge \bar Z_n \cong \bar Z_n
        \end{tikzcd} 
    \end{equation*}
    are the connecting morphisms in the systems $Z,\bar Z$, respectively
\end{definition} \begin{definition}[Duality pairing]\label{def:duality-pairing}
    Let $Z\in\Ob(\fP_\Re),\bar Z\in\Ob(\fP^*_\Re)$ be dual with duality morphisms $\epsilon,\eta$. Let $W\in\Ob\bP(\fC_\Re)$ and let \begin{equation*}
        \rho \in \fP_\Re(W,Z),\quad \bar\rho\in\fP^*_\Re(\bar W,\bar Z).
    \end{equation*}
    Let $\rho_m : W\to Z_m, \bar\rho_n : \bar W\to \bar Z_n$ be morphisms representing $\rho,\bar\rho$. Then, define \begin{equation*}
        \tilde\epsilon(\rho,\bar \rho) : \bar W \wedge W \xrightarrow{\bar\rho_n\wedge\rho_m} \bar Z_n\wedge Z_m \xrightarrow{\epsilon_{mn}} \bfS.
    \end{equation*}
    The pairing $\tilde\epsilon(\rho,\bar\rho)$ does not depend on the choices of representatives.
\end{definition}

We also consider real $\Z_4$-equivariant categories $\fC_{\Re,\Z_4},\fS_{\Re,\Z_4},\fS^*_{\Re,\Z_4}$. Here, we allow suspesions and desuspensions by the real sign representation $\tilde\R$ (where the generator acts as $-1$) and the complex 1-dimensional representation $\C$ (where the generator acts as $i$). The objects of $\fC_{\Re,\Z_4}$ are triples $(A,m,n)$ where $A$ is a $\Z_4$-space equivalent to a finite $\Z_4$-complex and $m\in 2\Z,n\in\Q$. The morphisms are \begin{equation*}
    \mathfrak{C}_{\Re,\Z_4}((A,m,n),(A',m',n')) = \colim_{k,l\to\infty}\big[ (\tilde\R^k\oplus\C^l)^+\wedge A, (\tilde\R^{k+m-m'}\oplus\C^{l+n-n'})^+\wedge A' \big]_{\Z_4}.
\end{equation*}
For a finite-dimensional real $\Z_4$-representation $E$ such that all irreducible subpresentations are isomorphic to either $\tilde\R$ or $\C$, there are suspension, desuspension functors $\Sigma^E,\Sigma^{-E}$ given on objects of $\fC_{\Re,\Z_4}$ by \begin{equation*}
    \Sigma^E(A,m,n) = (E^+\wedge A, m, n),\quad \Sigma^{-E}(A,m,n) = (E(\tilde{\R})^+\wedge A, m + 2\dim_\R E(\widetilde{\R}), n + \dim_\C E(\C)).
\end{equation*}
The categories $\fS_{\Re,\Z_4},\fS^*_{\Re,\Z_4}$ are defined completely analogously to the $\Z_2$-equivariant case. 

The $\Z_4$-equivariant category does not have the ambiguity in \cref{rmk:non-natural}, at least for suspensions and desuspensions by complex representations. If $E\cong \C^l \cong E'$, then $\Sigma^{-E'}\Sigma^{E}$ is canonically naturally isomorphic to the identity. Moreover, unlike in $\fC_\Re$, the na\"ive smash product already gives $\fC_{\Re,\Z_4}$ a symmetric monoidal structure without projectivizing.

\subsection{The perturbed CSD functional and its gradient flow} Consider a smooth, closed, oriented 3-manifold $Y$ equipped with an orientation-preserving involution $\sigma:Y\xrightarrow{\sim} Y$. Let $(\fs,\real)$ be a real $\spinc$ structure on $(Y,\sigma)$. Let $\cG_Y = \{u:Y\to S^1\}$ be the $L^2_{k+1}$ gauge group of $\fs$ and let $\cC_Y$ be the $L^2_{k}$ space of pairs $(B,\psi)$ where $B$ is a $\spinc$ connection on $\fs$ and $\psi$ is a section of the spinor bundle $W$. The gauge group $\cG_Y$ acts on $\cC_Y$ by \begin{equation*}
    u\cdot(B,\psi)=(B-u^{-1}du,u\psi).
\end{equation*}
The real structure $\real$ acts on sections of $W$ and induces an involution on $\cC_Y$ by \begin{equation*}
    (B,\psi)\mapsto(\real \circ B\circ \real,\real(\psi)).
\end{equation*}
There is a comptible involution on the gauge group given by $u\mapsto \sigma^*u^{-1}$. Fixed points of these and other associated involutions will be called \emph{real}. The group $\cG_Y^\real$ of real gauge transformations acts on $\cC_Y^\real$.

The unfolded spectrum invariants are defined using the gradient flow associated to appropriate perturbations of the Chern--Simons--Dirac functional. The perturbations are made to ensure that the functional is gauge-invariant and the real critical points are isolated modulo gauge. Choose a $\sigma$-invariant Riemannian metric $g$ on $Y$ and a base real $\spinc$ connection $B_0$ such that the curvature 2-form $F_{B_0^t}$ of the determinant connection is harmonic. More specifically, $F_{B_0^t} = 2\pi i \,\nu_0$ where $\nu_0$ is the unique harmonic representative for $-c_1(\sigma_Y)$. The choice of base connection give an identification \begin{equation*}
    \cC_{Y}^\real \cong \Omega^1(Y;i\R)^{-\sigma^*} \oplus \Gamma(W)^{\real}.
\end{equation*}
The \emph{balanced real Chern--Simons--Dirac (CSD) functional} $CSD_{\nu_0}^\real : \cC_Y^\real \to \R$ is \begin{equation*}
    CSD_{\nu_0}^\real(b,\psi) = -\frac 12 \int_Y \Big(b\wedge db - \star\langle\psi, \Dirac_{B_0+b}^\real\psi\rangle\Big). 
\end{equation*}
This is a perturbation of the CSD functional which is fully gauge-invariant, whereas the unperturbed CSD functional is only gauge-invariant modulo a period. Its formal $L^2$ gradient is \begin{equation*}
    \grad \,CSD_{\nu_0}^\real = ((\star db) + (\phi\phi^*)_0, \Dirac_{B_0+b}^\real\psi),
\end{equation*}
the real Seiberg--Witten operator on $Y$. 

Further perturbations of the CSD functional are needed to ensure that the real critical points are isolated modulo gauge. Specifically, perturbations can be constructed by starting with real cylinder functions in the sense of \cite[Definition~6.2]{li22} and building a space of extended cylinder functions as in \cite{khandhawit-lin-sasahira-i}. Let us spell this out. For a sequence $(f_j)_{j=1}^\infty$ of real cylinder functions and a sequence $(C_j)_{j=1}^\infty$ of positive real numbers, the \emph{space of extended cylinder functions} $\cP = \cP((C_j), (f_j))$ is the Banach space \begin{equation*}
    \cP = \Big\{ \sum_{j=1}^\infty \eta_j f_j \Bigmid \sum_{j=1}^\infty C_j|\eta_j| < \infty \Big\}.
\end{equation*}
For any sequence $(f_j)$, the sequence of constants $(C_j)$ may be chosen such that the analog of \cite[Proposition~2.2]{khandhawit-lin-sasahira-ii} holds for the perturbed CSD functional restricted to real configurations and such that there is a residual set of perturbations for which the gauge equivalence classes of real critical points are isolated in $\cB_Y^\real = \cC_Y^\real / \cG_Y^\real$. Fix such a sequence. We write $CSD_{\nu_0,f}$ for the functional perturbed by $f(b,\psi)=\bar f(b,\psi) + \nicefrac \delta 2 \lVert\phi\rVert_{L^2}^2$ where $\bar f$ is an extended cylinder function. To eliminate the infinite-dimensional gauge symmetry, we want to restrict to the Coulomb slice $\Coul_Y^\real = \{(b,\psi)\in\cC_Y^\real\mid d^*b=0\}$, which retains only the discrete action of the harmonic gauge group $\cG_Y^{h,\real}$. As in \cite{khandhawit-lin-sasahira-i}, there is a Coulomb projection $\Pi:\cC_Y^\real \to \Coul_Y^\real$ and an $L^2$ Riemannian metric such that $\vec F = \Pi_* \grad CSD_{\nu_0,f}^\real$ is the gradient of $\cL = CSD_{\nu_0,f}|_{\Coul_Y^\real}$.

Now assume that the stationary points of the vector field $-\vec F$ are isolated in $\Coul_Y^\real$ and consider the flow associated to $-\vec F$, whose flow lines (i.e., the negative gradient flow lines of $\cL$) are \emph{real Seiberg--Witten trajectories}. The vector field decomposes as $\vec F = l + c$ where $l=(\star d, \Dirac_{B}^\real)$ is a fixed fiberwise-linear operator and $c$ has nice compactness properties which allow the critical set to be isolated in an appropriate way. Because the harmonic gauge group contains a subgroup isomorphic to $H^1(Y;\Z)^{-\sigma^*}$, the critical points are unbounded except when $b_1(Y)^{-\sigma^*}=0$. However, we can isolate the critical set using a ``strip of balls" $\Str(R)$, the orbit of a ball of radius $R$ under the action of $\cG_Y^{h,\real}$.  The fundamental boundedness result is the following. The proof is the same as in the ordinary case. \begin{lemma}\label{lem:boundedness-full}
    \cite[Theorem~3.2]{khandhawit-lin-sasahira-i} There exists $R_0>0$ such that all finite-type (i.e., $L^2_K$-bounded) real trajectories are contained in the interior of $\Str(R_0)$.\qed
\end{lemma}

Given a pair of real numbers $\lambda,\mu$ with $\lambda < 0 \leq \mu$, let $V_{\lambda}^{\mu}$ denote the (finite-dimensional real) vector space spanned by real eignvectors of $l$ with eigenvalues in the interval $(\lambda,\mu]$, and let $\proj_{\lambda}^{\mu}$ be the $L^2$-orthogonal projection onto this subspace. An \emph{approximate(d) Seiberg–Witten trajectory} is a flow line of the vector field $-\vec F_{\lambda}^{\mu} = -\proj_{\lambda}^{\mu}\circ \vec F = -(l + \proj_{\lambda}^{\mu}\circ c)$ contained in $V_{\lambda}^{\mu}$. The fundamental boundedness result for approximate trajectories is the following. Again, the proof is the same as in the ordinary case. \begin{lemma}\label{lem:boundedness-approximate}
    \cite[Corollary~3.8]{khandhawit-lin-sasahira-i} Let $S\subseteq \Coul_{Y}^\real$ be closed and bounded. There exist constants $-\lambda_0,\mu_0,T_0 \gg 0$ depending on $S$ such that if $V_{\lambda}^{\mu} \supseteq V_{\lambda_0}^{\mu_0}$ and $T \geq T_0$, then all approximate trajectories $\gamma: [-T,T]\to V_{\lambda}^{\mu}$ contained in $S$ satisfy $\gamma(0)\in \operatorname{int}\Str(R_0)$ (where $R_0$ is the universal constant from \cref{lem:boundedness-full}).\qed
\end{lemma}

The construction of the unfolded Floer spectrum involves the choice of additional data to filter the flow along the unfolded harmonic directions. Let $\{h_1,\ldots,h_b\} \subseteq \cH^1(Y;i\R)^{-\sigma^*},\,b=b_1(Y)^{-\sigma^*}$ be a basis of harmonic forms which freely generate the image of $H^1(Y;2\pi i \Z)^{-\sigma^*}$. Use this basis to identify $\cH^1(Y;i\R)^{-\sigma^*}$ with $\R^b$ and let \begin{equation*}
    \proj_\cH = \proj_{1} \oplus \cdots \oplus \proj_{b} : \Coul_{Y}^\real \to \R^{b}
\end{equation*}
be the $L^2$-orthogonal projection onto the harmonic subspace. Let $\bar g$ be the step function used in \cite[\textsection~5]{khandhawit-lin-sasahira-i} and let $g_{j,\pm} = \bar g\circ \proj_j\pm \cL$. Let $\theta\in \R$ such that $g_{j,\pm}(x) \neq \theta$ for all critical points $x$ and all $j,\pm$ and let $R_1 > R_0$. Let $\lambda_n$, resp. $\mu_n$ be sequences of negative, resp. positive eigenvalues of $l$ such that $|\lambda_n|,|\mu_n|\to \infty$. With these choices made, define the \emph{transverse systems} \begin{equation*}
    J_m^\pm = \Big\{ x\in \Str(R_1) \,\Big|\, g_{j,\pm}(x) \leq \theta + m\,\forall j \Big\}
\end{equation*}
and their finite-dimensional approximations $J_{m,n}^\pm = J_m^\pm \cap V_{\lambda_n}^{\mu_n}$. \begin{lemma}\label{lem:transverse-systems-bounded}
    The sets $J_m^\pm$ are closed and bounded in the $L^2_k$ metric. Consequently, the finite-dimensional sets $J_{m,n}^\pm$ are compact.
\end{lemma} \begin{proof}
    The proof is the same as in the real case as in the ordinary case. The essential point is that a subset of $\Str(R_1)$ is bounded if and only if its image under $\proj_\cH$ is bounded.
\end{proof}
Cutoff functions are used to restrict the flow to a bounded neighborhood. Let $\chi_m : \Coul_{Y}^\real \to [0,1]$ be a smooth function with bounded support such that $\chi_m$ is identically 1 on an open set containing $J_{m+1}^\pm$.  Let $\phi_{m,n}$ denote the flow on $V_{\lambda_n}^{\mu_n}$ generated by the vector field $-\chi_m \vec F_{\lambda_n}^{\mu_n}$.

\subsection{The spectrum invariants} The Conley indices of the flows $\phi_{m,n}$ will be objects of $\fC_\Re$. The $\Z_2$-action is induced by the action by the group of constant real gauge transformations. The analysis of \cite[\textsection~5]{khandhawit-lin-sasahira-i} carries over to our setting so that we have the following. \begin{propdef}\label{propdef:attractor-type}
    \begin{enumerate}
        \item The set $J_{m,n}^+$ is an isolating neighborhood for the flow $\phi_{m,n}$, and the invariant subset $\inv(\phi_{m-1,n}, J_{m-1,n}^+)$ is an attractor in $\inv(\phi_{m,n},J_{m,n}^+)$ for the flow $\phi_{m,n}$. Consequently, there are $\Z_2$-equivariant Conley indices $I_{\Z_2}(\phi_{m,n},\inv(J_{m,n}^+))$ and attractor maps \begin{equation*}
            i_{m,n}^+ : I_{\Z_2}(\phi_{m,n},J_{m,n}^+) \to I_{\Z_2}(\phi_{m+1,n},\inv(J_{m+1,n}^+))=I_{\Z_2}(\phi_{m,n},\inv(J_{m+1,n}^+)).
        \end{equation*}
        \item Let $\bar V_\lambda^{0}$ be the orthogonal complement of $\cH^1(Y;i\R)$ in $V_{\lambda}^0$, let $I_{m,n}^+ = \Sigma^{-\bar V_{\lambda_n}^{0}}I_{\Z / 2}(\phi_{m,n},\inv(J_{m,n}^+))$, and let $\attractor_{m,n}^+ = \Sigma^{-\bar V_{\lambda}^{0}}i_{m,n}^+$. There for all $M > 0$ there exists $N_M > 0$ such that, for all $m\leq M, n\geq N_M$, there is a canonical isomorphism $\tilde\rho_{m,n}^+ : I_{m,n}^+ \to I_{m,n+1}^+$. The diagram \begin{equation*}
            \begin{tikzcd}
                I_{m,n}^+ \arrow[r,"\tilde\rho_{m,n}^+"] \arrow[d,"\attractor_{m,n}^+"'] & I_{m,n+1}^+ \arrow[d,"\attractor_{m,n+1}^+"] \\
                I_{m+1,n}^+ \arrow[r,"\tilde\rho_{m+1,n}^+"] & I_{m+1,n+1}^+
            \end{tikzcd}
        \end{equation*}
        commutes for all $m,n$ in this range.
    \end{enumerate}\qed
\end{propdef}

The set $J_{m,n}^-$ is a repeller in $J_{m+1,n}^-$. Setting $I_{m,n}^- = \Sigma^{-V_{\lambda_n}^0} I_{\Z_2}(\phi_{m,n}, \inv(J_{m,n})^-)$, analogous statements to \cref{propdef:attractor-type} hold for $J_{m,n}^-, I_{m,n}^-$ using the repeller maps. For an appropriately chosen increasing sequence of integers $n_1<n_2<n_3<\ldots$ we can make the following definition.
\begin{definition}[Spectrum invariants]
    The ind-spectrum invariant $\swf_\Re^A(Y, \fs, \sigma, \real, g, B_0; \Z_2)$ is the object of $\fS_\Re$ given by \begin{equation*}
        I_{1,n_1}^+ \longrightarrow I_{2,n_2}^+ \longrightarrow I_{3,n_3}^+ \longrightarrow \cdots
    \end{equation*}
    where the morphism from $I_{m-1,n_{m-1}}^+ \to I_{m,n_{m}}^+$ is  the composition \begin{equation*}
        \attractor_{m-1,n_m}^+ \circ \tilde\rho_{m-1,n_m - 1}^+ \circ \cdots \circ \tilde\rho_{m-1,n_{m-1}}^+.
    \end{equation*}
    The pro-spectrum invariant $\swf_\Re^R(Y, \fs, \sigma, \real, g, B_0; \Z_2)$ is the object of $\fS^*_\Re$ similarly given by \begin{equation*}
        I_{1,n_1}^- \longleftarrow I_{2,n_2}^- \longleftarrow I_{3,n_3}^- \longleftarrow \cdots.
    \end{equation*} 
\end{definition}

The $\swf_\Re$ invariants depend on the isomorphism class of $(Y,\sigma,\fs,\real)$ as well as the metric and connection. In the case that $c_1(\fs)$ is torsion (equivalently, $\nu_0=0$), there is a further normalization of the $\swf_\Re$ invariants, denoted $\SWF_\Re$, which completely eliminates the dependence on $(g,B_0)$. As in \cite{manolescu03,khandhawit-lin-sasahira-i}, the normalized invariant is defined as a formal suspension/desuspension by $\widetilde{\R}^{n}$ where $n=n(Y,\sigma,\fs,\real,g,B_0)$ is a rational correction term. This correction term should be the most canonical choice such that if $(g_s,B_{0,s}):s\in[0,1]$ is a smooth family, then the two corrections differ by the spectral flow of the real Dirac operator, i.e., \begin{equation}\label{eq:correction-term-difference}
    n(Y,\sigma,\fs,\real,g_0,B_0)-n(Y,\sigma,\fs,\real,g_1,B_{0,1})=\mathrm{sf}(-\Dirac^\real_{B_{0,s}}).
\end{equation}
In fact, we can take \begin{equation*}
    n(Y,\sigma,\fs,\real,g,B_0) = n(Y,\fs,g,B_0).
\end{equation*}
where $n(Y,\fs,g,B_0)$ is the correction term from \cite{manolescu03,khandhawit-lin-sasahira-i}. Indeed, the real spectral flow of the real Dirac operator agrees with the complex spectral flow of the ordinary Dirac operator. With the correction term defined, we can define the normalized invariants as formal rational suspensions/desuspensions. \begin{definition}[Normalized spectrum invariants]
    The normalized unfolded real Seiberg--Witten--Floer spectra are defined by \begin{equation*}
        \SWF^{A\text{ or }R}_\Re(Y,\sigma,\fs,\real) = (\swf_{\Re}^{A\text{ or }R}(Y,\sigma,\fs,\real,g,B_0), \,0, \,n(Y,\sigma,\fs,\real,g,B_0)).
    \end{equation*}
\end{definition}

\begin{theorem}\label{thm:invariance}
    Suppose $c_1(\fs)$ is torsion. Then, the normalized invariants $\SWF^{A}_\Re(Y,\sigma,\fs,\real)$, resp. $\SWF^{R}_\Re(Y,\sigma,\fs,\real)$ depend only on $(Y,\sigma,\fs,\real)$ as objects of $\bP(\fS_\Re)$, resp. $\bP(\fS^*_\Re)$ up to canonical isomorphism.
\end{theorem} \begin{proof}
    We have made a number of choices in the construction of the $\swf_\Re$ invariants which bleed into the definition of the normalized versions. The arguments in \cite[\textsection\textsection~6.2-6.3]{khandhawit-lin-sasahira-i} carry over to the real case to eliminate the dependence on all choices except for $(g,B_0)$. Let $(g_s,B_{0,s}):s\in[0,1]$ be a smooth family of metrics and base connections. Varying $s$ induces a canonical isomorphism \begin{equation*}
        \swf_\Re^{A\text{ or } R}(Y,\sigma,\fs,\real,g_{0},B_{0,0}) \cong \Sigma^{V}\swf_\Re^{A\text{ or } R}(Y,\sigma,\fs,\real,g_{1},B_{0,1})
    \end{equation*} 
    Where $V\cong\tilde\R^{\mathrm{sf}(-\Dirac_{B_0}^\real)}$ is a virtual representation. Since the correction term is chosen to satisfy \eqref{eq:correction-term-difference}, the objects \begin{equation*}
        \begin{gathered}
            \big(\swf_\Re^{A\text{ or } R}(Y,\sigma,\fs,\real,g_{0},B_{0,0}), \,0, \,n(Y,\sigma,\fs,\real,g_0,B_{0,0})\big) \\ \cong \Sigma^{-\tilde{\R}^{n(Y,\sigma,\fs,\real,g_0,B_{0,0})}}\Sigma^V \swf_\Re^{A\text{ or } R}(Y,\sigma,\fs,\real,g_{s_1},B_{0,s_1})
        \end{gathered}
    \end{equation*}
    and \begin{equation*}
        \begin{gathered}
            \big(\swf_\Re^{A\text{ or } R}(Y,\sigma,\fs,\real,g_1,B_{0,1}),\,0,\, n(Y,\sigma,\fs,\real,g_{1},B_{0,1})\big) \\ \cong \Sigma^{-\widetilde{\R}^{n(Y,\sigma,\fs,\real,g_{1},B_{0,1})}}\swf_\Re^{A\text{ or } R}(Y,\sigma,\fs,\real,g_{1},B_{0,1})
        \end{gathered}
    \end{equation*}
    are canonically isomorphic up to automorphisms of $\bfS$. 
\end{proof} 

In the case that $(\fs,\fr)$ is induced by a real $\spin$ structure $(\ft,\tilde\sigma)$, which implies $c_1(\fs)$ is torsion, the spectrum invariants can be refined to $\Z_4$-equivariant spectra, where the $\Z_4$-action comes from the action of the quaternion $j$. The $\spin$ invariants are well-defined up to canonical isomorphism even before passing to the projectivization, since varying the metric and base connection changes the spectrum at most by suspension by a complex $\Z_4$-representation. Note that the complex structure on the real Dirac index depends on the choice of real $\spin$ strucuture $(\ft,\tilde\sigma)$. If we forget the real $\spin$ structure, the real $\Z_4$-equivariant spectrum invariants are well-defined up to canonical isomorphism in $\bP(\fS_{\Re,\Z_4}), \bP(\fS^*_{\Re,\Z_4})$.

\begin{example}[The unlink]\label{ex:unlink-swf} The simplest real 3-manifold with $b_{1}^{-\sigma^*} > 0$ is $S^2 \times S^1$, where the involution $\sigma=\sigma_{U_2}$ realizes the branched double cover of the 2-component unlink. Let $\fs_{0}$ be the torsion $\spinc$ structure on $S^2\times S^1$ and $\real_0$ the unique real structure on $\fs_0$. Since $S^2\times S^1$ has a $\sigma$-invariant Riemannian metric with positive scalar curvature, the proof of \cite[Theorem~7.5]{khandhawit-lin-sasahira-i} applies to the real setting with $\delta=0$. The correction term is the same as in the ordinary case, where it is zero. The normalized invariants for $(S^2\times S^1, \fs_0,\sigma_{U_2},\real_0)$ are \begin{equation*}
    \SWF^A_\Re(S^2\times S^1,\sigma_{U_2},\fs_0,\real_0) \simeq \SWF^R_\Re(S^2\times S^1,\sigma_{U_2},\fs_0,\real_0) \simeq \bfS = (S^0,\,0,\,0).
\end{equation*}

\end{example} 

We now construct a duality between the real spectrum invariants for $Y,-Y$ which we need to formulate the gluing theorem. We only sketch the construction of the duality morphisms, following \cite[\textsection~4.4]{khandhawit-lin-sasahira-ii}. The proofs that they are well-defined and satisfy the duality properties are the same as in the non-real case. The invariant $\swf^A_\Re(Y,\sigma,\fs,\real,g,B_0;\Z_2)$ is represented by the direct system \begin{equation*}
    \swf_\Re^A(Y,\cdots) = I_1 \xrightarrow{j_1} I_2 \xrightarrow{j_2} I_3 \xrightarrow{j_3} \cdots
\end{equation*}
where $I_n = \Sigma^{-\bar V_{\lambda_n}^{0}}I_{\Z_2}(\inv(J_n^+\cap V_{\lambda_n}^{\mu_n}), \phi_n)$. Let $\underline{V}_{0}^{\mu_n}$ be the sum of eigenspaces with eigenvalues in $[0,\mu_n]$. Changing the orientation reverses the direction of the flow and the roles of the eigenvalues, and the pro-spectrum $\swf_\Re^R(-Y,\sigma,\fs,\real,g,B_0;\Z_2)$ is represented by \begin{equation*}
    \swf_\Re^R(-Y,\cdots) = \bar I_1 \xleftarrow{\bar j_1} \bar I_2 \xleftarrow{\bar j_2} \bar I_3 \xleftarrow{\bar j_3} \cdots
\end{equation*}
where $\bar I_n = \Sigma^{-\underline{V}_0^{\mu_n}}I_{\Z_2}(\inv(J_n^+\cap V_{\lambda_n}^{\mu_n}), \bar\phi_n)$. There exists a sequence $N_n$ of $\Z_2$-equivariant \emph{manifold isolating blocks} for $\inv(J_n^+\cap V_{\lambda_n}^{\mu_n})$, in the sense of \cite[Definition~3.21]{khandhawit-lin-sasahira-ii}. In particular $N_n\subseteq V_{\lambda_n}^{\mu_n}$ is a codimension zero compact submanifold and there is a decomposition \begin{equation*}
    \partial N_n = L_n\cup \bar L_n,  \quad \partial L_n = \partial\bar L_n = L_n\cap \bar L_n
\end{equation*}
such that $(N_n,L_n)$, resp. $(N_n,\bar L_n)$ are index pairs for $\inv(J_n^+\cap V_{\lambda_n}^{\mu_n})$ under the flows $\phi_n$, resp. $\bar \phi_n$. 

Following \cite{khandhawit-lin-sasahira-ii}, choose a small $\delta > 0$ and appropriate homotopy equivalences $a_n : N_n \to N_n \setminus (\bar L_n)_\delta$ and $b_n : N_n \to N_n \setminus (L_n)_\delta$ where $(-)_\delta$ denotes a $\delta$-neighborhood, and define maps \begin{equation*}
    \begin{gathered}
        \hat\epsilon_{n,n} : (N_n / \bar L_n) \wedge (N_n / L_n) \to B_\delta / S_\delta \\
        \hat\epsilon_{n,n}(x,y) = \begin{dcases}
            [b_n(x)-a_n(y)],\quad &\Vert b_n(x)-a_n(y) \Vert < \delta \\
            *,\quad &\text{otherwise.}
        \end{dcases}
    \end{gathered}
\end{equation*}
Let $\Dirac = \Dirac_{B_0}^\real$. Desuspending by $\bar V_{\lambda_n}^0 \oplus \underline{V}_{0}^{\mu_n} = V_{\lambda_n}^{\mu_n} \oplus \ker \Dirac$ gives a morphism $\epsilon_{n,n} : \bar I_n \wedge I_n \to \bfS^{-\ker \Dirac}$. For $m<n$, composing with attractor maps gives morphisms $\epsilon_{m,n} : \bar I_n \wedge I_m \to \bfS^{-\ker \Dirac}$. Now, take $R \gg 0$ so that $N_n\subseteq B_R$ and define \begin{equation*}
    \begin{gathered}
        \hat\eta_{n,n} : B_R / S_R \to (N_n / L_n) \wedge (N_n / \bar L_n) \\
        \hat\eta_{n,n}(x) = \begin{dcases}
            [x] \wedge [x],\quad & x\in N_n \\
            *,\quad &\text{otherwise}.
        \end{dcases}
    \end{gathered}
\end{equation*}
Desuspending gives a morphism $\eta_{n,n} : \bfS^{-\ker \Dirac} \to I_n\wedge \bar I_n$. For $m>n$, composing with repeller maps gives morphisms $\eta_{m,n} : \bfS^{-\ker \Dirac} \to I_m \wedge \bar I_n$. The data $\epsilon, \eta$ define a duality between the Floer spectra up to a grading shift by the Dirac kernel. This grading shift disappears for the normalized invariants.

%% file: sections/unfolded-bf.tex
In this section, we define real versions of the unfolded relative Bauer--Furuta invariants, following \cite{khandhawit-lin-sasahira-ii}. For us, the type-A, resp. type $R$ invariants take the form of morphisms in the categories $\bP(\fS_\Re)$, resp. $\bP(\fS^*_\Re)$. We then adapt the arguments of \cite[\textsection~6]{khandhawit-lin-sasahira-ii} to prove the gluing theorem for the real Bauer--Furuta invariants of closed 4-manifolds.

\subsection{Hilbert bundles and the Seiberg--Witten map}\label{section:sw-maps} Let $X$ be a smooth, compact, oriented 4-manifold with boundary $\partial X=Y$ and let $\sigma$ be an orientation-preserving involution on $X$. For simplicity, assume that $X,Y$ are connected and the fixed point sets $X^\sigma,Y^\sigma$ are non-empty of codimension 2, and choose a basepoint $o\in Y^\sigma$.  Let $(\fs_X,\real_X)$ be a real $\spinc$ structure on $(X,\sigma)$ and let $(\fs_Y,\real_Y)$ the induced real $\spinc$ structure on $Y$. Let $g$ be a $\sigma$-invariant Riemannian metric on $X$ with a long cylindrical collar isometric to $C_L = [-L,0]\times Y$, $L\gg 0$, let $g_0=g|_Y$, and let $B_0$ be a base real $\spinc$ connection on $Y$. 

Let $\Omega^1_{CC}(X)$ be the space of 1-forms on $X$ satisfying the double-Coulomb condition. In the case that $Y$ is connected, a 1-form on $X$ satisfies the \emph{double-Coulomb condition} \cite{khandhawit15} if \begin{equation*}
    d^*a=0\text{ on }X,\quad d^*\bft\, a=0\text{ on }Y, \quad \text{and }\int_{Y} \bft \star a = 0
\end{equation*} 
where $\bft : \Lambda^*T^*X|_{Y} \to \Lambda^*T^*Y \subseteq \Lambda^*T^*X|_{Y}$ is the orthogonal projection to forms which are tangent to $Y$ along the boundary. Importantly, if a form is harmonic on $X$ and satisfies the double-Coulomb condition, then its tangential part is harmonic on $Y$. There are identifications \begin{equation}\label{eq:double-coulomb-harmonic}
    H^1(X;\R) \cong \cH^1_{CC}(X) = \Omega^1_{CC}(X) \cap \cH^1(X)
\end{equation}
and \begin{equation}
    \begin{gathered}
        H^1(X,Y;\R) \cong \ker(H^1(X;\R) \to H^1(Y;\R)) \oplus \frac{H^0(Y;\R)}{H^0(X;\R)} \cong \\
        \ker(H^1(X;\R) \to H^1(Y;\R)) \cong \cH^1_{DC}(X) = \cH^1(X) \cap \Omega^1_{CC}(X) \cap \ker(i_{\partial}^* : \Omega^1(X) \to \Omega^1(Y))
    \end{gathered}
\end{equation}
The \emph{based harmonic gauge group} is \begin{equation}\label{eq:double-coulomb-gauge-group}
    \cG_X^{h,o} \cong \big\{ u : X \to S^1 \bigmid u(o) = 1, u^{-1}\,du\in\cH^1_{CC}(X;i\R) \big\}.
\end{equation}
The double-Coulomb condition implies that harmonic gauge transformations on $X$ are also harmonic on $Y$. The inclusion into the full gauge group induces an isomorphism $\cG_{X}^{h,o} \cong \pi_0(\cG_X) = H^1(X;\mathbb{Z})$. The \emph{relative based harmonic gauge group} $\cG_{X,Y}^{h,o}$ is the subgroup of $\cG_X^{h,o}$ corresponding to $\ker(H^1(X)\to H^1(Y))$. Since we assumed that $Y$ is connected and chose the basepoint to be in $Y$, it follows that $\cG_{X,Y}^{h,o}$ is the subgroup of harmonic gauge transformations that are identically 1 on the boundary. These identifications are all equivariant so that we have identifications of the real parts. 

The real double-Coulomb slice is $\Coul_{CC,X,k+\nicefrac 12}^{\real} = L^2_{k+\nicefrac 12}(\Omega^1_{CC}(X;i\R)^{-\sigma^*} \oplus \Gamma(W_X^+)^{\real})$. The group of $L^2_{k+\nicefrac 32}$ based relative harmonic real gauge transformations acts on the double-Coulomb slice and we write the quotient as \begin{equation*}
    \cW = \cW_\Re(X,Y) = \Coul_{CC,X,k+\nicefrac 12}^{\real} / \cG_{X,Y,k+\nicefrac 32}^{h,o,\real}.
\end{equation*}
We would like to interpret $\cW$ as a Hilbert bundle over the real Picard torus \begin{equation*}
    \Pic^0_\Re(X,Y) = \frac{\ker(H^1(X;\R)^{-\sigma^*} \to H^1(Y;\R)^{-\sigma^*})}{\ker(H^1(X;\Z)^{-\sigma^*} \to H^1(Y;\Z)^{-\sigma^*})} \cong \cH^1_{DC}(X; i\R)^{-\sigma^*} / \cG_{X,Y}^{h,o,\real}.
\end{equation*}
Then, the relative Seiberg--Witten map can be defined as a bundle map $\cW\to\cV$ where $\cV$ is the Hilbert bundle given by \begin{equation*}
    \cV = L^2_{k-\nicefrac 12} \big( \Omega^2_+(X;i\R)^{-\sigma^*} \oplus \Gamma(W_X^-)^{\real} \big) \times \cH^1_{DC}(X)^{-\sigma^*} / \cG^{h,o,\real}_{X,Y}
\end{equation*} 
projecting orthogonally to $\Pic^0_\Re(X,Y)$. We define a pair of projections on $\cW$ as follows. Choose a collection $\alpha$ of loops in $X$ representing a basis for $\coker(H_1(Y;\R)^{-\sigma_*}\to H_1(X;\R)^{-\sigma_*})$ and a collection $\beta$ of loops in $Y$ representing a basis for a subspace complementary to $\ker(H_1(Y;\R)^{-\sigma_*}\to H_1(X;\R)^{-\sigma_*})$, such that $\sigma$ preserves each loop setwise. Then, there are projections \begin{equation*}
    \begin{gathered}
        \tilde p_\alpha : \Coul_{CC,X}^{\real} \to \cH^1_{DC}(X)^{-\sigma^*} \\
        \tilde p_{\beta} : \Coul_{CC,X}^{\real} \to \R^{\beta}.
    \end{gathered}
\end{equation*} For $(a,\phi)\in \Coul_{CC,X}^{\real}$, we define $\tilde p_\alpha(a,\phi)$\footnote{We use the convention that a tilde should signify something ``upstairs''. This means that, sometimes, our use of the tilde is opposite that in \cite{khandhawit-lin-sasahira-i,khandhawit-lin-sasahira-ii}.} to be the unique 1-form in $\cH^1_{DC}(X)^{-\sigma^*}$ such that \begin{equation*}
    \int_{\alpha_i} -i\, a = \int_{\alpha_i} \tilde p_\alpha(a,\phi) \text{ for all }\alpha_i\in\alpha
\end{equation*}
while we define $\tilde p_\beta(a,\phi)$ to be the vector \begin{equation*}
    \tilde p_{\beta}(a,\phi) = \Big( \int_{\beta_i} -i\,\bft\,a\Big)_{\beta_i\in\beta}.
\end{equation*}
These projections together record the coordinates of $(a,\phi)$ in $H^1(X;\R)^{-\sigma^*}$. The map $\tilde p_\alpha$ is equivariant with respect to the relative real gauge group action and with respect to the real structure, and the induced map \begin{equation*}
    p_\alpha : \cW \to \Pic^0_\Re(X,Y)
\end{equation*}
gives $\cW$ its bundle structure. As in \cite[\textsection~5.1]{khandhawit-lin-sasahira-ii}, there is a fiberwise norm $\Vert\cdot\Vert_{F}$ making $(\cW,p_\alpha)$ a Hilbert bundle. The projection $\tilde p_{\beta}$ is invariant under the relative gauge group action and so descends to a vector-valued function $p_{\beta} : \cW \to \R^{\beta}$. 

We will also need the restriction map $r:\cW \to \Coul_{Y}^{\real}$ induced by $\tilde r : (a,\phi)\mapsto (\bft\,a,\phi|_{Y})$. If we did not assume $Y$ to be connected or we did not choose the basepoint to be in $Y$, we would need to twist the restriction map $\tilde r$ by ``based path data'' as in \cite{khandhawit-lin-sasahira-ii} to make it gauge invariant. The choice of such data becomes more complicated in the real case, and it is especially not obvious how to make a good choice when different components of the boundary are not joined by a component of $X^\sigma$.

Now, we define the various incarnations of the Seiberg--Witten monopole map that we will need. As in \cref{section:3-manifold-invariants}, let $B_0$ be a real $\spin^c$ connection on $Y$ with harmonic curvarture $F=2\pi i \nu_0$. Let $A_0$ be a real harmonic $\spin^c$ connection on $X$ that takes the form $\frac {d}{dt} + B_0$ on a collar $C_3=[-3,0]\times Y$. Let $\omega_0\in\Omega^2(X;i\R)^{-\sigma^*}$ be a closed $\sigma$-anti-invariant 2-form such that $\omega_0|_{C_3} = \frac 12 \,F$, let $\chi : [-3,0] \to [0,1]$ be a smooth cutoff function satisfying $\chi|_{[-3,-2]}\equiv 0$, $\chi|_{[-1,0]}\equiv 1$, and $0 \leq \chi' \leq 2$, and let $f=(\bar f, \delta)$ be a perturbation as in \cref{section:3-manifold-invariants} so that the real critical points are isolated modulo gauge. We define a perturbation $q$ supported on the collar as in \cite[\textsection~5.2]{khandhawit-lin-sasahira-ii} by combining the cutoff function with the 3-manifold perturbation. 
\begin{definition}[Seiberg--Witten map]
    The \emph{Seiberg--Witten map} is \begin{equation*}
    \begin{gathered}
            sw_\Re : \Coul_{CC,X}^{\real} \to L^2_{k-\nicefrac 12} \big( \Omega^2_+(X;i\R)^{-\sigma^*} \oplus \Gamma(W_X^-)^{\real} \big) \\
            sw_\Re(a,\phi) = \big( d^+a,\, \Dirac^+_{A_0+i h}\phi \big) + \Big( \frac 12 \,F_{A_0^t}^+ - (\phi\phi^*)_0 -\omega_0^+, \;(a-ih)\cdot \phi \Big) + q(a,\phi).
        \end{gathered}
    \end{equation*}
    where $h=\tilde p_\alpha(a,\phi)$. Combining the Seiberg--Witten map with the projection $p_\alpha$ defines a map \begin{equation*}
        \widetilde{SW}_\Re = (sw_\Re, \tilde p_\alpha) : \Coul_{CC,X}^{\real} \to L^2_{k-\nicefrac 12} \big( \Omega^2_+(X;i\R)^{-\sigma^*} \oplus \Gamma(W_X^-)^{\real} \big) \times \cH^1_{DC}(X)^{-\sigma^*}
    \end{equation*}
    which induces a bundle map $SW_\Re : \cW \to \cV$. We write $\widetilde{SW}_\Re = \tilde L + \tilde Q$ where $\tilde L = (d^+,\Dirac_{A_0}^{+,\real},\tilde p_\alpha)$, and, correspondingly, $SW_\Re = L + Q$.
\end{definition} 
As in \cref{section:3-manifold-invariants}, let $V_{\lambda}^{\mu} \subseteq \Coul_{Y}^{\real}$ be the sum of eigenspaces with eigenvalues in $(\lambda,\mu]$ and let $\proj_{\lambda}^{\mu}$ be the orthogonal projection to $V_{\lambda}^{\mu}$. We also write $V_{-\infty}^{\mu}$ for the $L^2$-span of eigenvectors with eigenvalue at most $\mu$ and $\proj_{-\infty}^{\mu}$ for the corresponding orthogonal projection.  The map \begin{equation*}
    (L, \proj_{-\infty}^{\mu} \circ r) : \cW \to \cV \oplus V_{-\infty}^{\mu}
\end{equation*}
is fiberwise Fredholm. Apply Kuiper's theorem and fix a trivialization of the bundle $\cV$. Let $-\lambda_n, \mu_n$ be sequences of real numbers tending to $+\infty$ and let $U_n$ be a sequence of finite-dimensional subspaces of $L^2_{k-\nicefrac 12} ( \Omega^2_+(X;i\R)^{-\sigma^*} \oplus \Gamma(W_X^-)^{\real} )$ such that the orthogonal projection $\proj_{U_n}$ converges pointwise to the identity and such that the fibers of $(L, \proj_{-\infty}^{\mu_n} \circ r)$ as a bundle map over $\Pic^0_{\Re}(X,Y)$ are transverse to $U_n$. Let $V_n = U_n \oplus V_{\lambda_n}^{\mu_n}$ and let $W_n = (L, \proj_{-\infty}^{\mu_n} \circ r)^{-1}(V_n)$. Following \cite[\textsection~5.2]{khandhawit-lin-sasahira-ii}, the \emph{finite-dimensional approximation to the Seiberg--Witten map} is \begin{equation*}
    SW_{\Re,n} = L + \proj_{U_n}\circ \,Q : W_n \to U_n.
\end{equation*}

\subsection{The relative invariants} Consider the family of real Dirac operators over $\Pic^0_\Re(X,Y)$, defined as follows. Let $H^{-}$ be the closure in $L^2_k(\Gamma(W_Y))^{\real}$ of the span of eigenvectors of $\Dirac_{B_0}^{\real}$ with non-positive eigenvalues and let $\Pi^{-}$ be the orthgonal projection to $H^{-}$. The map \begin{equation*}
    \begin{gathered}
        \tilde{\bfD} : L^2_{k+\nicefrac 12}(W^+_X)^{\real}\times \cH^1_{DC}(X)^{-\sigma^*} \longrightarrow L^2_{k-\nicefrac 12}(W_X^-)^\real \times H^{-} \times \cH^1_{DC}(X)^{-\sigma^*} \\
        \tilde{\bfD}(\phi, h) = \big( \Dirac_{A_0+ih}\phi,\, \Pi^-(\phi|_Y),\, h \big)
    \end{gathered}
\end{equation*}
descends to a family of real Dirac operators over $\Pic^0_\Re(X,Y)$, which we call $\bfD^\real$. The Thom spectrum associated to the virtual index bundle $\Ind(\bfD^\real)$ gives a well-defined object \begin{equation*}
    Th(\Dirac^\real) \in \bP(\fC_\Re).
\end{equation*}
There is a description of $Th(\Dirac^\real)$ better adapted to our situation, which goes as follows. Let $\cW_{\beta} = p_{\beta}^{-1}(0) \subseteq \cW$ and let $W_{n,\beta} = W_n\cap \cW_{\beta}$. This is a family of finite-dimensional subbundles. Let $B(W_{n,\beta}, R)$, resp. $S(W_{n,\beta}, R)$ be the ball, resp. sphere bundles of radius $R$. Let $H^+$ be a maximal positive-definite subspace for the intersection form on $\im(H^2(X,Y;\R)\to H^2(X;\R))^{-\sigma_*}$. Then, $Th(\Dirac^\real)$ is canonically isomorphic to the suspension/desuspension \begin{equation*}
    \Sigma^{H^+ -\,U_n - \bar V_{\lambda_n}^{0}} B(W_{n,\beta}, R) / S(W_{n,\beta}, R).
\end{equation*}
We write $\bfT_\Re(X,\sigma,o,\fs_X,\real_X,g_0,B_0)$ for the formal desuspension $\Sigma^{-H^+}Th(\Dirac^\real)$. Like with the 3-manifold invariants, when $c_1(\fs_Y)$ is torsion, the normalized spectrum \begin{equation*}
    \bfT_\Re(X,\sigma, o, \fs_X,\real_X) = \Sigma^{-\tilde \R^n}\bfT_\Re(X,\sigma,o,\fs_X,\real_X,g_0,B_0)
\end{equation*}
is independent of the metric and base connection, where $n=n(Y,\fs,g_0,B_0)$.

At this point, we have the requisite setup to define the relative invariants. For $\epsilon, R,R'>0$ and $n\in\bN$, consider the sets $K = K(n,\epsilon,R,R'),S = S(n,\epsilon,R,R')\subseteq V_{\lambda_n}^{\mu_n}$ given by \begin{equation*}
    \begin{gathered}
        K = \Str(R') \cap p_{-\infty}^{\mu_n}\circ r\Big( SW_{\Re,n}^{-1}(B(U_n,\epsilon)) \cap B(W_{n,\beta}, R) \Big) \\
        S = \Str(R') \cap p_{-\infty}^{\mu_n}\circ r\Big( SW_{\Re,n}^{-1}(B(U_n,\epsilon)) \cap S(W_{n,\beta}, R) \Big)  \\
        \cup \Big(\partial\,\Str(R')\Big) \cap p_{-\infty}^{\mu_n}\circ r\Big( SW_{\Re,n}^{-1}(B(U_n,\epsilon)) \cap B(W_{n,\beta}, R) \Big)
    \end{gathered}
\end{equation*}
Note that $S\subseteq K$. By the arguments of \cite[\textsection\textsection~5.3-5.4]{khandhawit-lin-sasahira-ii}, there exist $R,R'>0$ and $m\in\bN$ such that $r(B(\cW,R))\cap\Str(R') \subseteq J_{m}^+$ and such that the following holds. \begin{lemma}\label{lem:pre-index}\cite[Proposition~5.17]{khandhawit-lin-sasahira-ii}
    There exist $N\in\bN$ and $\epsilon_0>0$ such that for all $n\geq N, \epsilon < \epsilon_0$, the pair $(K,S)$ is a pre-index pair in the isolating neighborhood $J_{m,n}^+$.\qed
\end{lemma} 
By the definitions of $K,S$ there is a well-defined map \begin{equation*}
    \begin{gathered}
        v^A : B(W_{n,\beta}, R) / S(W_{n,\beta}, R) \to \big(B(U_n,\epsilon) / S(U_n, \epsilon)\big) \wedge \big( K / S \big) \\ 
        v^A(x) = \begin{dcases}
            [SW_{\Re,n}(x)] \wedge [p_{-\infty}^{\mu_n}(x)]\,,&\quad \Vert SW_{\Re,n}(x) \Vert \leq \epsilon \text{ and }p_{-\infty}^{\mu_n}\circ r(x) \in K \\
            [S]\,,&\quad \text{otherwise}
        \end{dcases}
    \end{gathered}
\end{equation*}
and since $(K,S)$ is a pre-index pair, there is a canonical map $K / S \to I(\inv(J_{m,n}^+),\phi_n)$ which combines with the map $v$ above to give a morphism in $\bP(\fC_\Re)$. \begin{definition}
    The maps $v^A$ induce morphisms $\psi_{m,n} : \bfT_\Re \to I_{m,n}^+$ for all $n\gg m\gg 0$. This family of morphisms represents a morphism \begin{equation*}
        \underline{\mathrm{bf}}^{A}_\Re(X,\sigma,o,\fs_X,\real_X,g_0,B_0) : \bfT_\Re(X,\sigma,o,\fs_X,\real_X,g_0,B_0) \to \swf^{A}_\Re(Y,\sigma,\fs_Y,\real_Y,g_0,B_0)
    \end{equation*}
    in $\bP(\fS_\Re)$, the \emph{type-A real relative Bauer--Furuta invariant}. When $c_1(\fs_Y)$ is torsion, formally desuspending gives the normalized invariant \begin{equation*}
        \BF^{A}_\Re(X,\sigma,o,\fs_X,\real_X) : \bfT_\Re(X,\sigma,o,\fs_X,\real_X) \to \SWF^{A}_\Re(Y,\sigma,\fs_Y,\real_Y).
    \end{equation*}
\end{definition} 

To define the type-R invariant, we view $X$ as a cobordism $X^\dagger : -Y \to \emptyset$. Since we have been working without incoming boundary to this point (and our construction in some sense necessitates this), let us spell out how the reversal is done. For $\epsilon, R>0$ and $m,n\in\bN$, consider the sets $K=K(m,n,\epsilon,R), S=S(m,n,\epsilon,R)$ given by
\begin{equation*}
    \begin{gathered}
        K = J_{m,n}^- \cap \,p_{-\infty}^{\mu_n}\circ r\Big( SW_{\Re,n}^{-1}(B(U_n,\epsilon)) \cap B(W_{n}, R) \Big) \\
        S = J_{m,n}^- \cap \,p_{-\infty}^{\mu_n}\circ r\Big( SW_{\Re,n}^{-1}(B(U_n,\epsilon)) \cap S(W_{n}, R) \Big) \\
        \cup \Big( \partial\,J_{m,n}^- \Big) \cap \,p_{-\infty}^{\mu_n}\circ r\Big( SW_{\Re,n}^{-1}(B(U_n,\epsilon)) \cap B(W_{n}, R) \Big).
    \end{gathered}
\end{equation*}
Note the use $W_n$ in place of $W_{n,\beta}$ in the above expressions. Then, for all $m$ there exist $\epsilon_0,R_0,N$ such that for all $\epsilon \leq \epsilon_0, n\geq N, R\geq R_0$, the pair $(K,S)$ is a pre-index pair in the isolating neighborhood $J_{m,n}^{-}$. Following the same construction as above, we can define a map \begin{equation*}
    v^R : B(W_{n}, R) / S(W_{n}, R) \to \big(B(U_n,\epsilon) / S(U_n, \epsilon)\big) \wedge \big( K / S \big)
\end{equation*}
which induces the requisite morphism in $\bP(\fC_\Re)$. \begin{definition}
    Let $V = \coker(H^1(X;\R)^{-\sigma^*} \to H^1(Y;\R)^{-\sigma^*})$. The maps $v^R$ induce morphisms $\psi_{m,n} : \Sigma^{-V}\bfT_\Re \to I_{m,n}^-$ for all $n\gg m > 0$. This family of morphisms represents a morphism \begin{equation*}
        \underline{\mathrm{bf}}^{R}_\Re(X,\sigma,o,\fs_X,\real_X,g_0,B_0) : \Sigma^{-V}\bfT_\Re(X,\sigma,o,\fs_X,\real_X,g_0,B_0) \to \swf^{R}_\Re(Y,\sigma,\fs_Y,\real_Y,g_0,B_0)
    \end{equation*}
    in $\bP(\fS_\Re^*)$, the \emph{type-R real relative Bauer--Furuta invariant}. When $c_1(\fs_Y)$ is torsion, formally desuspending gives the normalized invariant \begin{equation*}
        \BF^{R}_\Re(X,\sigma,o,\fs_X,\real_X) : \Sigma^{-V}\bfT_\Re(X,\sigma,o,\fs_X,\real_X) \to \SWF^{R}_\Re(Y,\sigma,\fs_Y,\real_Y).
    \end{equation*}
    When $c_1(\fs_y)$ is torsion, the normalized type-R invariant is defined analogously to the normalized type-A invariant.
\end{definition} \begin{example}[Disks and tubes]\label{ex:disks-and-tubes}
    The simplest real 4-manifolds for which we might want to study the unfolded relative invariants are $B^3\times S^1$, resp. $S^2\times D^2$ with involutions realizing the doubled branched cover of $B^4$ over $D\sqcup D$, resp. $A$ as in \cref{section:tubing}. By \cref{ex:unlink-swf}, the type-A and type-R invariants of the boundary are both $\bfS$. The relative invariants take values in the quotient $\pi_{0,\Z_2}^{s}(\bfS) / \Aut_{\fC_\Re}(\bfS) \cong \cA(\Z_2) / \cA(\Z_2)^\times$ where $\cA(\Z_2)$ is the Burnside ring. By the same argument as used in \cite[Example~1.4]{khandhawit-lin-sasahira-ii}, we have \begin{equation*}
        \underline{\operatorname{BF}}^A_\Re \big( B^3 \times S^1 \big) = \underline{\operatorname{BF}}^A_\Re \big( S^2\times D^2 \big) = \underline{\operatorname{BF}}^R_\Re \big( B^3 \times S^1 \big) = 1
    \end{equation*}
    and \begin{equation*}
        \underline{\operatorname{BF}}^R_\Re \big( S^2\times D^2 \big) = 0.
    \end{equation*}
\end{example}

\subsection{Gluing}\label{subsection:gluing} Having defined the relative invariants, we now move on to the gluing theorem for closed manifolds, that being our main object of interest. Let $X$ be a smooth, closed, oriented 4-manifold and $\sigma$ an orientation-preserving involution of $X$. Let $Y\subseteq X$ be a separating connected hypersurface preserved by $\sigma$, so that we have a $\sigma$-invariant decomposition $X = X_+\cup_Y X_-$ with $\partial X_\pm=\pm Y$. Let $(\fs_X,\real_X)$ be a real $\spinc$ structure on $(X,\sigma)$ and let $(\fs_\pm,\real_\pm)$, resp. $(\fs_Y,\real_Y)$ be the restrictions to $X_\pm$, resp. $Y$. Let $g$ be a $\sigma$-invariant Riemannian metric on $X$ such that $X$ contains a $\sigma$-equivariant isometric copy of the neck $N_L = [-L,L] \times (Y, g_0)$ with $Y=\{0\}\times Y$, and let $A_0$ be a base real $\spinc$ connection so that $A_0|_{N_L} = \frac{d}{dt} + B_0$. Assume that $Y^\sigma$ (and hence $X^\sigma,X_+^\sigma,X_-^\sigma$) is non-empty of codimension 2, and choose a basepoint $o\in Y^\sigma$. With this setup, the relative invariants \begin{equation*}
    \begin{gathered}
        \underline{\mathrm{bf}}^A_\Re(X_+) : \bfT_\Re(X_+) \to \swf^A_\Re(+Y) \\
        \underline{\mathrm{bf}}^R_\Re(X_-) : \Sigma^{-V}\bfT_\Re(X_-) \to \swf^R_\Re(-Y)
    \end{gathered}
\end{equation*}
are defined, where $V=\coker(H^1(X_-;\R)^{-\sigma^*} \to H^1(Y;\R)^{-\sigma^*})$. The real Bauer--Furuta invariant of the closed 4-manifold, which we call \begin{equation*}
    \operatorname{BF}_\Re(X) = \operatorname{BF}_\Re(X,\sigma,o,\fs,\real) : \bfT_\Re(X) \to \bfS
\end{equation*}
is defined following \cite{baraglia}, where we use the basepoint to specify the requisite splitting of the harmonic gauge group. For the gluing theorem, we make the additional assumption \begin{equation*}
    \im\big( H^1(X_+;\R)^{-\sigma^*} \to H^1(Y;\R)^{-\sigma^*} \big) \subseteq \im\big( H^1(X_-;\R)^{-\sigma^*} \to H^1(Y;\R)^{-\sigma^*} \big).
\end{equation*}
The duality pairing $\tilde\epsilon\big(\underline{\mathrm{bf}}^A_\Re(X_+),\, \underline{\mathrm{bf}}^R_\Re(X_-)\big)$ defined using the duality between $\swf^A_\Re(Y)$ and $\swf^R_\Re(-Y)$ takes the form of a morphism \begin{equation*}
    (\Sigma^{-V}\bfT_\Re(X_-)) \wedge \bfT_\Re(X_+) \longrightarrow \bfS^{-\ker\Dirac_{B_0}^{\real}}.
\end{equation*} 
With the current setup, there is an identification $\bfT_\Re(X)|_{\Pic^0_\Re(X,Y)} = \Sigma^{\ker\Dirac}((\Sigma^{-V}\bfT_\Re(X_-)) \wedge \bfT_\Re(X_+))$.

\begin{theorem}\label{thm:gluing}
    Following \cref{def:duality-pairing}, let $\tilde\epsilon$ be the duality pairing of morphisms induced by the duality between $\swf^A_\Re(Y)$ and $\swf^R_\Re(-Y)$. With the setup as above, \begin{equation*}
        \operatorname{BF}_\Re(X)|_{\Pic^0_\Re(X,Y)} = \Sigma^{\ker \Dirac_{B_0}^{\real}}\tilde\epsilon\big(\underline{\mathrm{bf}}^A_\Re(X_+),\, \underline{\mathrm{bf}}^R_\Re(X_-)\big).
    \end{equation*}
\end{theorem}

\noindent Before proving \cref{thm:gluing}, let us see how it implies \cref{thm:surgery}. \begin{proof}[Proof of \cref{thm:surgery}]
    Let $\bar \nu(\gamma) = S^1\times B^3$ be an equivariant, framed tubular neighborhood so that $X_\gamma = (X\setminus \nu(\gamma))\cup D^2\times S^2$. Let $Y = \partial \bar\nu(\gamma) \cong S^1\times S^2$. Varying the basepoint $o$ within the same component of $X^\sigma$ does not change the real Bauer--Furuta invariant, so we may choose an auxiliary basepoint $o'\in Y^\sigma$ in the same component. By \cref{thm:gluing}, we have \begin{equation*}
        \operatorname{BF}_\Re(X,o,\ldots)|_{\Pic^0_\Re(X,\gamma)} = \operatorname{BF}_\Re(X,o,\ldots)|_{\Pic^0_\Re(X,Y)} = \tilde\epsilon(\mathrm{bf}^A_\Re(S^1\times B^3,o',\ldots), \mathrm{bf}^R_\Re(X\setminus \nu(\gamma),o',\ldots))
    \end{equation*}
    and \begin{equation*}
        \operatorname{BF}_\Re(X_\gamma,o_\gamma,\ldots) = \operatorname{BF}_\Re(X_\gamma,o_\gamma,\ldots)|_{\Pic^0_\Re(X_\gamma,Y)} = \tilde\epsilon(\mathrm{bf}^A_\Re(D^2\times S^2,o',\ldots), \mathrm{bf}^R_\Re(X\setminus \nu(\gamma),o',\ldots)).
    \end{equation*}
    By \cref{ex:disks-and-tubes}, the relative invariants $\mathrm{bf}^A_\Re(S^1\times B^3),\mathrm{bf}^A_\Re(D^2 \times S^2)$ are both the identity $\bfS\to \bfS$, so $\operatorname{BF}_\Re(X_\gamma) = \operatorname{BF}_\Re(X)|_{\Pic^0_\Re(X,\gamma)}.$
\end{proof}

In the remainder of this section, we explain the proof of \cref{thm:gluing}, following \cite[\textsection~6]{khandhawit-lin-sasahira-ii} and \cite[\textsection~2.3]{miyazawa}. Let us recall some preliminaries. We previously used the double-Coulomb condition to identify the de-Rham cohomology of 4-manifolds with boundary with certain spaces of harmonic forms. Similarly, there is an isomorphism \begin{equation}\label{eq:relative-cohomology}
    \tau : H^1(X,Y;\R) \xlongrightarrow{\sim} \Big\{ h\in \cH^1_{CC}(X,Y)\;\Big|\; \bft_Y h \emph{ is exact} \Big\}
\end{equation}
where $\cH^1_{CC}(X,Y)$ is the space of harmonic 1-forms on $X$ satisfying the double-Coulomb condition \begin{equation*}
    d^*a = 0, \quad d^*(\bft_Y a) = 0, \quad \int_Y\bft_Y(\star a) = 0.
\end{equation*}

Let $\alpha_+,\alpha_-,\beta$ be collections of loops in $X_+,X_-,Y$ such that $\alpha^\pm$ represents a basis for $\coker(H_1(Y;\R)^{-\sigma_*}\to H_1(X_\pm;\R)^{-\sigma_*})$ and $\beta$ represents a basis for a subspace complementary to $\ker(H_1(Y;\R)^{-\sigma_*}\to H_1(X_+;\R)^{-\sigma_*})$, and such that $\sigma$ preserves each loop setwise. Let $\Omega^1(X,\alpha\cup\beta)$ be the space of 1-forms which integrate to zero on every loop in $\alpha^+\cup\alpha^-\cup\beta$. Let \begin{equation*}
    \begin{gathered}
        \tilde l_X, \tilde c_X : L^2_{k+\nicefrac 12}\Big( \Omega^1(X, \alpha\cup\beta; i\R)\oplus \Gamma(W^+_X)^\real\Big) \times H^1(X,Y) \to L^2_{k-\nicefrac 12}\Big( \Omega^2_+(X;i\R)^{-\sigma^*} \oplus \Gamma(W^-_X)^\real \Big) \\
        \tilde l_X(a, \phi, h) = \Big( d^+ a, \Dirac^+_{A_0+i\tau(h)} \phi, h \Big) \\
        \tilde c_X(a,\phi, h) = \Big( \frac 12 F^+_{A_0^t} - (\phi\phi^*)_0, a\cdot \phi, h \Big).
    \end{gathered}
\end{equation*}
Then, \begin{equation*}
    \tilde{sw}_{\Re,X} = \tilde{l}_X + \tilde{c}_X
\end{equation*}
descends to a bundle map $sw_\Re = sw_{\Re,X} = l_X+c_X$ over $\Pic^0_\Re(X,Y)$. The relative invariant $\operatorname{BF}_\Re|_{\Pic^0_\Re(X,Y)}$ is defined using the restriction to the Coulomb slice, which we call $sw_\Re|_{\ker d^*} : \cW|_{\Pic^0_\Re(X,Y)} \to \cV|_{\Pic^0_\Re(X,Y)}$. Recall that the SWC construction is a general procedure for building and comparing Bauer--Furuta type invariants. The pair $(l_X|_{\ker d^*}, c_X|_{\ker d^*})$ is an \emph{SWC pair} \cite[Definition~2.18]{miyazawa},\footnote{Perhaps this should be called an $SW$ pair, since we do not see the appearance of a Conley index.} and the strategy to prove the gluing theorem is to show that this pair is \emph{stably c-homotopic} to a pair representing $\tilde\epsilon\big(\underline{\mathrm{bf}}^A_\Re(X_+), \underline{\mathrm{bf}}^R_\Re(X_-)\big)$. \\

\noindent\emph{Proof of \cref{thm:gluing}.}

\subsubsection{The duality pairing} The first step is to define a concrete map representing $\tilde\epsilon\big(\underline{\mathrm{bf}}^A_\Re(X_+), \underline{\mathrm{bf}}^R_\Re(X_-)\big)$. Let $\mu_n$ be an increasing sequence of positive real numbers such that $\mu_n\to\infty$ and let $U_n(X_\pm)$, $W_n(X_\pm)$, $W_{n,\beta}(X_+)$ be finite-dimensional approximations as in the construction of the relative invariants, using the eigenspaces $V_{-\mu_n}^{\mu_n}$. Following the arguments of \cite[\textsection~6.2]{khandhawit-lin-sasahira-ii}, we have \begin{lemma}\label{lem:duality-pairing} \cite[Proposition~6.10]{khandhawit-lin-sasahira-ii}
    For an appropriate choice of parameters $R_+,R_-,\epsilon,\epsilon'$, the duality pairing is represented by a suitable desupsension of the map \begin{equation*}
        B\big(W_{n,\beta}(X_+),R_+\big)^+ \wedge B\big(W_{n}(X_-),R_-\big)^+ \to B\big(U_n(X_+),\epsilon\big)^+ \wedge B\big(U_n(X_-),\epsilon\big)^+ \wedge B\big(V_{-\mu_n}^{\mu_n}(Y), \epsilon'\big)^+
    \end{equation*} given by \begin{equation*}
        x_+\wedge x_- \mapsto SW_{\Re,n,X_+}(x_+)\wedge SW_{\Re,n,X_-}(x_-)\wedge \big(r(x_+) - r(x_-)\big).
    \end{equation*}\qed
\end{lemma}

\subsubsection{The Seiberg--Witten map on $X$} Now, we begin to deform the Bauer--Furuta map $sw_\Re|_{\ker d^*}$. Let us fix names for some Hilbert bundles. We write \begin{equation*}
    \begin{gathered}
        \tilde\scrW_+ = L^2_{k+\nicefrac 12}\Big( \Omega^1(X_+, \alpha_+\cup\beta;i\R)^{-\sigma^*} \oplus \Gamma(W^+_{X_+})^\real\Big) \\
        \tilde\scrW_- = L^2_{k+\nicefrac 12}\Big( \Omega^1(X_-, \alpha_-;i\R)^{-\sigma^*} \oplus \Gamma(W^+_{X_-})^\real\Big) \\
        \tilde\scrW = L^2_{k+\nicefrac 12}\Big( \Omega^1(X, \alpha\cup\beta;i\R)^{-\sigma^*} \oplus \Gamma(W^+_{X})^\real\Big) \\
        \tilde\scrV_\pm = L^2_{k-\nicefrac 12}\Big( \Omega^0(X_\pm; i\R)^{-\sigma^*} \oplus \Omega^2_+(X_\pm; i\R)^{-\sigma^*} \oplus \Gamma(W^-_{X_\pm})^\real\Big) \\
        \tilde\scrV = L^2_{k-\nicefrac 12}\Big( \Omega^0(X; i\R)^{-\sigma^*} \oplus \Omega^2_+(X; i\R)^{-\sigma^*} \oplus \Gamma(W^-_{X})^\real\Big).
    \end{gathered}
\end{equation*}
We write the associated Hilbert bundles over $\Pic^0_\Re(X,Y)$ as, e.g., $\scrW = \tilde\scrW / \cG^{h,o,\real}_{X,Y}$. As in \cite{manolescu03, khandhawit-lin-sasahira-ii}, we start deforming the Bauer--Furuta map by moving the Coulomb condition $d^*=0$ from the domain to the map, using the surjectivity of $d^* : \Omega^1(X,\alpha\cup\beta) \to \Omega^0(X)^{-\sigma^*}$. \begin{lemma}\cite[Lemma~6.14]{khandhawit-lin-sasahira-ii}
    The real relative Bauer--Furuta invariant $\operatorname{BF}_\Re(X)|_{\Pic^0_\Re(X,Y)}$ is obtained from the SWC construction on the pair $(d^* \oplus l_X, 0 \oplus c_X) : \scrW  \longrightarrow \scrV.$ \qed
\end{lemma}

\subsubsection{Gluing Sobolev spaces} The next few steps amount to gluing up the targets and domains of the Seiberg--Witten maps over $X_-,X_+$. Heuristically, we glue sections of bundles over $X_-,X_+$ with the same boundary values and normal derivatives up to some order. First, let us glue the domains. Given a $\sigma$-anti-invariant 1-form $a$ on $X$, we get a connection on $(\Lambda^*T^* X)^{-\sigma^*}\oplus \Gamma(W^+_X)^\real$ by combining the Levi-Civita connection and the connection $A_0 + ia$. Let $\vec n$ denote the normal vector to $Y\subseteq X$ which orients $X_+$ and let $\nabla_{a,\vec n}$ denote the covariant derivative in the $\vec n$ direction using the connection associated to $a$. Let \begin{equation*}
    \tilde\scrY_r = L^2_{r}\Big( \Omega^1(Y;i\R)^{-\sigma^*} \oplus \Omega^0(Y;i\R)^{-\sigma^*} \oplus \Gamma(W_Y)^\real \Big)
\end{equation*}
and define a family of maps \begin{equation*}
    \begin{gathered}
        \tilde D^{(m)} : \tilde\scrW_+ \times \tilde\scrW_- \times H^1(X,Y;\R)^{-\sigma^*} \longrightarrow \tilde\scrY_{k-m} \times H^1(X,Y;\R)^{-\sigma^*} \\
        \tilde D^{(m)}(x_+,x_-,h) = \big( \nabla_{\tau(h),\vec n}^{(m)} x_+|_Y - \nabla_{\tau(h),\vec n}^{(m)} x_-|_Y, h \big)
    \end{gathered}
\end{equation*}
where $\tau$ is as in \eqref{eq:relative-cohomology}. These maps $\tilde D^{(m)}$ descend to bundle maps $D^{(m)} : \scrW \to \scrY_r$ over the relative real Picard torus where $\scrY_r = (\tilde\scrY_r \times H^1(X,Y;\R)^{-\sigma^*}) / \cG^{h,o,\real}_{X,Y}$. Let $\scrW_{+,-} = (\scrW_+ \times \scrW_- \times H^1(X,Y;\R)^{-\sigma^*}) / \cG^{h,o,\real}_{X,Y}$ and define $\scrV_{+,-}$ similarly. There is an inclusion of subbundles $\scrV \subseteq \scrV_{+,-}$. Let $\operatorname{proj}$ be the orthogonal projection to this subbundle. Let $l_{+,-} = (d^* \oplus l_{X_+}, d^* \oplus l_{X_-})$ and let $c_{+,-} = (c_{X_+}, c_{X_-})$. The main gluing result for the domains is the following. The proof is the same as in the non-real case. \begin{lemma}\label{lem:gluing-domains}
    \cite[Lemma~6.16]{khandhawit-lin-sasahira-ii} The pair of maps \begin{equation*}
        \begin{gathered}
            \Big( (\operatorname{proj} \circ l_{+,-}, D^{(k)},D^{(k-1)}, \cdots D^{(0)}),\; ( \operatorname{proj} \circ c_{+,-}, 0, 0, \ldots, 0) \Big) : 
            \scrW_{+,-} \to \scrV \oplus \bigoplus_{r=0}^{k} \scrY_{r}
        \end{gathered}
    \end{equation*} 
    is an SWC pair and is stably $c$-homotopic to $(d^* \oplus l_X, c_X\oplus 0)$. \qed
\end{lemma}
\noindent Next, let us glue the targets. Define \begin{equation*}
    \begin{gathered}
        \tilde E^{(m)} : \scrV_+ \times \scrV_- \times H^1(X,Y;\R)^{-\sigma^*} \longrightarrow \scrY_{k-1-m} \times H^1(X,Y;\R)^{-\sigma^*} \\
        \tilde E^{(m)}(x_+,x_-,h) = \big( \nabla_{\tau(h),\vec n}^{(m)} x_+|_Y - \nabla_{\tau(h),\vec n}^{(m)} x_-|_Y, h \big).
    \end{gathered}
\end{equation*}
These descend to bundle maps $E^{(m)}$ over the relative Picard torus. Again, we have a gluing result and the proof is the same as in the non-real case. \begin{lemma}\label{lem:gluing-targets}
    \cite[Proposition~6.17]{khandhawit-lin-sasahira-ii} The pair of maps \begin{equation*}
        \Big( (\operatorname{proj} \circ l_{+,-}, E^{(k-1)}\circ l_{+,-}, \cdots E^{(0)}\circ l_{+,-}, D^{(0)}),\; (\operatorname{proj} \circ c_{+,-}, E^{(k-1)}\circ c_{+,-}, \cdots E^{(0)}\circ c_{+,-}, 0) \Big)
    \end{equation*}
    is an SWC pair and is stably $c$-homotopic to $(d^* \oplus l_X, c_X\oplus 0)$. \qed
\end{lemma}

\noindent As in \cite{khandhawit-lin-sasahira-ii}, we can apply the Sobolev space gluing lemma \cite[Lemma~3]{manolescu03} to obtain the following. \begin{lemma}\label{lem:sobolev-gluing}
    \cite[Lemma~6.19]{khandhawit-lin-sasahira-ii} The bundle map \begin{equation*}
        (\operatorname{proj}, E^{(k-1)}, \cdots E^{(0)}) : \scrV_{+,-} \to \scrV \oplus \bigoplus_{r=0}^{k-1} \scrY_{k-1-r}
    \end{equation*}
    is an isomorphism.
\end{lemma}

\noindent Combining \cref{lem:gluing-targets,lem:sobolev-gluing}, we have the following. \begin{lemma}\label{lem:get-rid-of-E}
    \cite[Lemma~6.20]{khandhawit-lin-sasahira-ii} The real relative Bauer--Furuta invariant $\operatorname{BF}_\Re(X)|_{\Pic^0_\Re(X,Y)}$ is obtained from the SWC construction on the pair $((l_{+,-}, D^{(0)}), (c_{+,-}, 0))$. \qed
\end{lemma}

\subsubsection{Deforming the boundary gauge conditions} The next steps in deforming the Seiberg--Witten map involve changing the gauge fixing condition and gauge group action along the boundary. First, we deform the gauge-fixing condition. The Hodge theorem gives a decomposition $\tilde\scrY_k = \Coul_Y^\real \oplus H$ where $H = L^2_k(\Omega^0(Y;i\R)^{-\sigma^*} \oplus (\im d)^{-\sigma*})$. With respect to this decomposition, we write $D^{(0)} = (D_Y,D_H)$. The component $D_H$ can be thought of as fixing the gauge along $Y$. We can write $D_H$ more explicitly as follows. Recall that a 1-form $a\in\Omega^1(X)$ decomposes along the boundary as $a|_Y = \bft\, a + \bfn\, a$. Let $\bft_0 a$ be the $L^2(\Omega^1(Y))$-orthogonal projection of $\bft\, a$ to $\im d$. Let $\bfn_0 a = c - \operatorname{avg}_Y(c)$ where $\bfn\, a = c\,dt$. Then, we have \begin{equation*}
    D_H\big((\phi_+,a_+),(\phi_-,a_-)\big) = \big(\bft_0(a_+) - \bft_0(a_-), \;\bfn_0(a_+) - \bfn_0(a_-)\big).
\end{equation*}
Then, we can define a 1-parameter deformation of $D_H$ by \begin{equation*}
    D_{H,t}\big((\phi_+,a_+),(\phi_-,a_-)\big) = \big( \bft_0(a_+)-\bft_0(a_-),\; t\,\bar{d}^*(\bft_0(a_+)+\bft_0(a_-)) + (1-t)\,(\bfn_0(a_+) - \bfn_0(a_-))\big)
\end{equation*}
where $\bar{d}^* = d^*(dd^{*})^{-\nicefrac 12} : L^2_{k}(i\,\im d) \to L^2_{k}(\Omega^0_0(Y;i\R))$ where $\Omega^0_0(Y)$ is the space of functions with mean zero. Note that in our situation, $\Omega^0(Y)^{-\sigma^*} = \Omega^0_0(Y)^{-\sigma^*}$. We have the following. \begin{lemma}\label{lem:rho-isomorphism}
    Let $W\subseteq L^2_{k+\nicefrac 32}(X_+)^{-\sigma^*}\times L^2_{k+\nicefrac 32}(X_-)^{-\sigma^*}$ be the subspace of functions $(f_+,f_-)$ such that \begin{enumerate}
        \item $\Delta f_\pm = 0$ 
        \item $f_\pm(o) = 0$, and
        \item $f_+|_Y = f_-|_Y$.
    \end{enumerate}
    For all $t\in[0,1]$, the map $\rho_t : W \to L^2_{k}(Y)^{-\sigma^*}$ defined by \begin{equation*}
        \rho_t(f_+,f_-) = 2t\, \bar{d}^*d(f_+|_Y) + (1-t)\big(\partial_{\vec n}f_+|_Y - \partial_{\vec n}f_-|_Y\big)
    \end{equation*}
    is an isomorphism.
\end{lemma}\begin{proof}
    This follows from \cite[Lemma~6.21]{khandhawit-lin-sasahira-ii} using the fact that $\rho_t$ is $\sigma^*$-equivariant.
\end{proof}\begin{lemma}\label{lem:boundary-gauge-fixing}
    For all $t\in[0,1]$, the pair $((l_{+,-},D_Y,D_{H,t}),\; (c_{+,-},0,0))$ is a SWC pair. As such, the pair at time $t=1$ is $c$-homotopic to the pair at time $t=0$.
\end{lemma}\begin{proof}
    The proof is the same as the proof of \cite[Proposition~6.22]{khandhawit-lin-sasahira-ii}, with \cref{lem:rho-isomorphism} serving the role of \cite[Lemma~6.21]{khandhawit-lin-sasahira-ii}.
\end{proof}

Having deformed the gauge-fixing operator, we now deform the gauge action of $H^1(X,Y;i\R)$ to an action that is more suited to the desired boundary conditions on $X_+,X_-$. So far, we have been using the identification \eqref{eq:relative-cohomology}. Let us call this $\tau : H^1(X,Y;\R) \to \cH^1_{CC}(X,Y)\subseteq \cH^1(X)$. We deform the map $\tau$ as follows. For $h\in H^1(X,Y;\R)$, let \begin{equation*}
    \xi_t(h) = \rho_t^{-1}(2t\,\bar{d}^*(\bft\,\tau(h)))
\end{equation*}
and let \begin{equation*}
    \tau_t(h) = (\tau(h)|_{X_+},\tau(h)|_{X_-}) - d\xi_t(h) \in \cH^1(X_+)^{-\sigma^*} \oplus \cH^1(X_-)^{-\sigma^*}.
\end{equation*}
Let $u_t(h)=(u_+,u_-)$ where $u_\pm = u_{t,\pm}(h)$ is the unique gauge transformation on $X_\pm$ satisfing $u_\pm(o) = 1$ and $u_\pm^{-1} \,du_\pm = \tau_t(h)$. Now, we have a family of gauge actions \begin{equation*}
    u_t : H^1(X,Y;\Z) \longrightarrow \cG_{X_+} \times \cG_{X_-}
\end{equation*}
and a family maps $\tilde l_X^t, \tilde c_X^t$ obtained by replacing $\tau(h)$ with $\tau_t(h)$ in the definitions of $\tilde l_X,\tilde c_X$. The family of gauge actions on $\scrW_\pm$ and $\scrV_\pm$ give 1-parameter families of bundles over the relative real Picard torus. The gauge actions are compatible with these maps so that they define bundle maps over $\Pic^0_\Re(X,Y) \times [0,1]$. The maps $\tilde D_Y, \tilde D_{H,1}$ descend to $D^t_Y, D^t_H$, respectively. We then have the following. \begin{lemma}\label{lem:gauge-action}
    The pair $((l^1_X,D^1_Y,D^1_{H}),(c^1_X,0,0))$ is a SWC pair and is $c$-homotopic to the pairs in \cref{lem:boundary-gauge-fixing}. \qed
\end{lemma}

The map $D^{(0),1} = (D_Y^1,D_H^1)$ measures the difference in boundary values of configurations over $X_+$ and $X_-$. Let \begin{equation*}
    \begin{gathered}
        D_{Y,\Coul} : \big(\Coul(X_+,\beta) / \cG^{h,o,\real}_{X_+,Y} \big)\times \big(\Coul(X_-,\beta) / \cG^{h,o,\real}_{X_-, Y} \big)\longrightarrow \Coul(Y)^\real \\
        D_{Y,\Coul}([x_+],[x_-]) = r(x_+) - r(x_-).
    \end{gathered}
\end{equation*} After transferring conditions from maps to back to domains we arrive at the following. The proof is the same as in the non-real case.

\begin{lemma}
    \cite[Corollary~6.25]{khandhawit-lin-sasahira-ii} Let $SW_{\Re,X_\pm} = L_\pm + Q_\pm$ be the Seiberg--Witten maps over $X_\pm$, as in \cref{section:sw-maps}. Then, the pair $((L_+,L_-,D_{Y,\Coul}), (Q_+, Q_-, 0))$ is stably $c$-homotopic to the pair in \cref{lem:gauge-action}.\qed
\end{lemma}

\noindent This brings us to a comparison of the Seiberg--Witten maps over $X$ and over $X_+,X_-$. The remainder of the proof follows from the same analytic bounds as in the non-real case; cf. also \cite[Lemma~2.31]{miyazawa}.

\qed